\documentclass[11pt,a4paper]{amsart}
\usepackage[T1]{fontenc}
\usepackage[utf8]{inputenc}
\usepackage{amsmath,amssymb,amsthm,mathtools,booktabs,enumitem}
\usepackage[margin=2.8cm]{geometry}
\usepackage[colorlinks,allcolors=blue]{hyperref}

\newtheorem{theorem}{Theorem}[section]
\newtheorem{proposition}[theorem]{Proposition}
\newtheorem{lemma}[theorem]{Lemma}
\newtheorem{corollary}[theorem]{Corollary}
\newtheorem{mainthm}{Theorem}

\theoremstyle{definition}
\newtheorem{definition}[theorem]{Definition}

\newtheorem{remark}[theorem]{Remark}

\newcommand{\R}{\mathbb{R}}
\newcommand{\Z}{\mathbb{Z}}
\newcommand{\N}{\mathbb{N}}
\newcommand{\C}{\mathbb{C}}
\newcommand{\GL}{\mathrm{GL}}
\newcommand{\Or}{\mathrm{O}}
\newcommand{\KO}{\mathrm{KO}}
\newcommand{\rKO}{\widetilde{\mathrm{KO}}}
\newcommand{\K}{\mathrm{K}}
\newcommand{\JO}{\mathrm{JO}}
\newcommand{\FS}{\Phi_S}
\newcommand{\cJ}{\mathcal{J}}
\newcommand{\rJO}{\widetilde{\JO}}
\newcommand{\im}{\operatorname{im}}
\newcommand{\inv}{\operatorname{inv}}
\newcommand{\ind}{\operatorname{ind}}
\newcommand{\sfl}{\operatorname{sf}}
\newcommand{\mred}{\mathfrak m}
\newcommand{\mM}{\mu_{\mathrm{Morse}}}
\newcommand{\scal}[2]{\langle #1,#2\rangle}

\title[A family spectral flow]{A family spectral flow and several-parameter\\ bifurcation of critical points}
\author{Nils Waterstraat}
\subjclass[2020]{Primary 58E07; Secondary 58J30, 47A53, 19L20, 37B30, 37J20}
\keywords{Bifurcation of critical points, spectral flow, topological K-theory, J-homomorphism, Conley index, Hamiltonian systems}

\begin{document}

\begin{abstract}
By a theorem of Fitzpatrick, Pejsachowicz and Recht, critical points of a path of functionals bifurcate from a trivial branch if the spectral flow of the Hessians does not vanish. We extend this theorem to families that are parametrised by a compact contractible space $X$. If the Hessians are Fredholm, possibly strongly indefinite, and invertible on a closed subspace $A\subset X$, then the spectral flow of the Hessians is no longer an integer but a class in $\KO^1(X,A)$, and we show that there is bifurcation if the $J$-homomorphism does not vanish on this class. This detects bifurcation that is invisible to both the index bundle and the spectral flow along paths, as illustrated by an example involving two periodically forced oscillators that depend on three parameters. The proof combines finite-dimensional reductions with Bartsch's Conley index over a space. In order to compute the spectral flow, we extend crossing forms and the comparison principle from paths to several parameters, where vector bundles take the place of integers, and we apply both methods to periodic solutions of Hamiltonian systems.
\end{abstract}

\maketitle

\section{Introduction}
Let $H$ be a real separable Hilbert space, let $X$ be a topological space and let $f:X\times H\to\R$ be a continuous family of $C^2$-functionals, i.e.\ every $f_\lambda=f(\lambda,\cdot)$ is $C^2$, and $\nabla f_\lambda(u)$ and $D^2f_\lambda(u)$ depend continuously on $(\lambda,u)$. We assume that $0\in H$ is a critical point of $f_\lambda$ for all $\lambda\in X$. A point $\lambda^*\in X$ is called a \emph{bifurcation point} if every neighbourhood of $(\lambda^*,0)$ in $X\times H$ contains elements $(\lambda,u)$ such that $u\neq0$ is a critical point of $f_\lambda$. We suppose that the Hessians $L_\lambda=D^2f_\lambda(0)$ are Fredholm. Bifurcation points can only occur where $L_\lambda$ is not invertible.\\
For $X=[a,b]$ and $L_a$, $L_b$ invertible, Fitzpatrick, Pejsachowicz and Recht showed in \cite{FPR} that there is a bifurcation point if the spectral flow of the path $L$ does not vanish. The spectral flow is an integer that was introduced by Atiyah, Patodi and Singer \cite{APS}. If the operators $L_\lambda$ are essentially positive, then it is the difference of the Morse indices at the endpoints, but it is also defined for strongly indefinite operators, where the Morse indices are infinite. A short proof of this theorem for continuous families of $C^2$-functionals was given in \cite{PejWa}. There the problem is first reduced to finite dimensions, where the spectral flow becomes a difference of Morse indices, and bifurcation is then obtained from the continuation property of the Conley index.\\
What takes the place of this integer-valued invariant if the functionals depend on several parameters? If $X$ is a more general space, then the theorem can be applied along paths in $X$, see \cite{PejWa,PoWaDIE,WaFam}. This only uses information about the components of the set where $L_\lambda$ is invertible. The aim of this paper is to extend the argument in \cite{PejWa} to several parameters in such a way that it takes into account the topology of this set in higher dimensions. That such an extension should be possible is also suggested in the introduction of \cite{Pej24}.\\
From now on, let $X$ be a compact contractible space and let $A\subset X$ be a non-empty closed subspace such that $L_\lambda$ is invertible for all $\lambda\in A$. It is natural to assume that $X$ is contractible. If the functionals depend on $n$ real parameters that can be varied independently of each other in compact intervals, then the parameter space is an $n$-dimensional cube. Hence the most important example is $(X,A)=(D^n,S^{n-1})$. Moreover, as bifurcation is a local phenomenon, our results can also be applied on small balls in more general parameter spaces, e.g.\ in manifolds.\\
By \cite{FPR}, there are invertible operators $M_\lambda$, depending continuously on $\lambda\in X$, such that $M_\lambda^*L_\lambda M_\lambda$ is a compact perturbation of a fixed symmetry if the operators $L_\lambda$ are strongly indefinite. Hence they can be approximated by symmetric matrices, which are invertible for $\lambda\in A$, and the negative eigenspaces of these matrices are a vector bundle $E$ over $A$. In Section \ref{sec:def} we show that the class of this bundle modulo product bundles only depends on $L$.\\
To make this precise, let $i:A\to X$ be the inclusion. As $X$ is contractible, all bundles over $X$ are trivial, and so the image of $i^*:\KO(X)\to\KO(A)$ is the subgroup $\Z$ that is generated by the class of the product line bundle. The exact sequence of the pair $(X,A)$ yields a surjective homomorphism $\delta:\KO(A)\to\KO^1(X,A)$ with kernel $i^*\KO(X)$. We call

\[
\sfl(L;X,A)=\delta([E])\in\KO^1(X,A)
\]
the \emph{spectral flow} of the family $L$. If we fix a base point $\lambda_0\in A$, then $\delta$ is an isomorphism from $\rKO(A)=\ker(\KO(A)\to\KO(\{\lambda_0\}))$ onto $\KO^1(X,A)$, and under this identification

\begin{equation}\label{eq:sfbased}
\sfl(L;X,A)=[E]-[\Theta^r]\in\rKO(A),\qquad r=\dim E_{\lambda_0},
\end{equation}
where $\Theta^r$ is the product bundle with fibre $\R^r$. The element in $\KO^1(X,A)$ does not depend on the base point, and the same is true for \eqref{eq:sfbased} if $A$ is connected. In general, a change of the base point only adds an integer to \eqref{eq:sfbased}, see Lemma \ref{lem:base}. For $X=[a,b]$ and $A=\{a,b\}$ we obtain the ordinary spectral flow in $\KO^1(X,A)\cong\Z$, and for $X=D^n$ and $A=S^{n-1}$, $n\geq2$, the group is $\rKO(S^{n-1})$.\\
Let $J:\KO(A)\to\JO(A)$ be the quotient map to the group of stable fibre homotopy classes of sphere bundles. It maps $\rKO(A)$ to the corresponding reduced group $\rJO(A)$, and thus $J(\sfl(L;X,A))\in\rJO(A)$ is defined by \eqref{eq:sfbased}. Whether this element is trivial does not depend on the base point either. Our main result is the following bifurcation theorem.

\begin{mainthm}\label{thm:bif}
Let $X$ be compact, metrisable, contractible and locally contractible, i.e.\ every point of $X$ has arbitrarily small compact contractible neighbourhoods. Let the Hessians $L_\lambda$ of $f_\lambda$ at $0$ be Fredholm for $\lambda\in X$ and invertible for $\lambda\in A$. If

\[
J(\sfl(L;X,A))\neq0\in\rJO(A),
\]
then there is a bifurcation point in $X\setminus A$.
\end{mainthm}

For $X=[a,b]$ this is the theorem of Fitzpatrick, Pejsachowicz and Recht. For $(X,A)=(D^n,S^{n-1})$ and $n=2,3$, the spectral flow is an element of $\Z_2$, and there is bifurcation if it does not vanish. For $n=5$ it is an integer, and there is bifurcation if it is not divisible by $24$, see Corollary \ref{cor:sphere}.\\
Theorem \ref{thm:bif} finds bifurcation that is neither detected by the spectral flow along paths nor by the index bundle, which is used for families of Fredholm maps without a variational structure. Indeed, let $(X,A)=(D^n,S^{n-1})$. If $n\geq2$, then every path in $X$ with endpoints in $A$ is homotopic with fixed endpoints to a path in $A$, and so its spectral flow vanishes. If $n\equiv3,5$ mod $8$, then also the index bundle of $L$ vanishes by Theorem \ref{thm:ind} below, whereas $J(\sfl(L;X,A))$ can be non-trivial. By Theorem \ref{thm:osc}, this happens for a system of two coupled oscillators that depends on three parameters.\\
For finite-dimensional $H$ and $X=D^n$, Theorem \ref{thm:bif} is due to Bartsch \cite{Bartsch92}, whose Conley index over a space replaces the ordinary Conley index that was used in \cite{PejWa}. If the operators $L_\lambda$ are essentially positive, then their negative spectral subspaces $E^-(L_\lambda)$ have finite dimension and are the fibres of a vector bundle $E^-(L)$ over $A$, see Section \ref{sec:red}. We call

\[
\mM(L)=[E^-(L)]-[\Theta^{r}]\in\rKO(A),\qquad r=\dim E^-(L_{\lambda_0}),
\]
the \emph{Morse class} of $L$, where $\lambda_0\in A$ is the base point.

\begin{mainthm}\label{thm:morse}
If $L_\lambda$ is essentially positive for all $\lambda\in X$, then $\sfl(L;X,A)=\mM(L)\in\rKO(A)$. In particular, there is a bifurcation point in Theorem \ref{thm:bif} if $J(\mM(L))\neq0$.
\end{mainthm}
If the variational structure is ignored, then the family $L$ has an index bundle $\ind(L)\in\KO^0(X,A)$, which is the basis for the bifurcation theory of families of Fredholm maps, see \cite{SkiWaInd} and the references there. For $n=1$ this is the parity in $\Z_2$, and it is the reduction of the spectral flow modulo $2$ by \cite[Proposition 3.10]{FPR}. Let $\eta$ be the generator of $\KO^{-1}(\mathrm{pt})\cong\Z_2$.

\begin{mainthm}\label{thm:ind}
We have $\ind(L)=\eta\cdot\sfl(L;X,A)\in\KO^0(X,A)$.
\end{mainthm}
In particular, the index bundle always vanishes for $(X,A)=(D^n,S^{n-1})$ and $n\equiv3,5$ mod $8$, as we claimed above. In Section \ref{sec:comp} we compute the spectral flow at regular crossings, and in Section \ref{sec:osc} we obtain the following application. Let $\sigma_1,\sigma_2,\sigma_3$ be the Pauli matrices, acting on $\C^2=\R^4$. The Hamiltonian $\frac12|z|^2$ on $\C^2$ describes two uncoupled harmonic oscillators of the same frequency. We perturb it by three parameters, where $\lambda_1$ and $\lambda_2$ couple the oscillators and $\lambda_3$ is a detuning of their frequencies, and by a periodic forcing.

\begin{mainthm}\label{thm:osc}
For $\lambda\in\R^3$ consider the Hamiltonian system $\dot z=i\,\nabla_z\mathcal H_\lambda(t,z)$ on $\C^2$, where

\[
\mathcal H_\lambda(t,z)=\tfrac12|z|^2+\tfrac12\scal{(\lambda_1\sigma_1+\lambda_2\sigma_2+\lambda_3\sigma_3)z}{z}+R_\lambda(t,z),\qquad z\in\C^2,
\]
and $R$ is any perturbation that is $2\pi$-periodic in $t$, satisfies the assumptions of Section \ref{sec:ham}, and is such that $D^2_zR_\lambda(t,0)=0$. Then non-constant $2\pi$-periodic solutions bifurcate from the trivial solution $z=0$ at $\lambda=0$. Let $L$ be the family of Hessians at $z=0$ of the action functionals, whose critical points are the $2\pi$-periodic solutions. On every small ball about $0\in\R^3$ the index bundle of $L$ vanishes, and so does the spectral flow of $L$ along every path in this ball with endpoints different from $0$.
\end{mainthm}
The same three parameters appear for the Foucault pendulum with an anisotropic suspension and a vibrating pivot, see Corollary \ref{cor:pendulum}.\\
The spectral flow of paths satisfies a comparison principle, which was used in \cite{PejWa} to estimate it for Hamiltonian systems with non-autonomous linearisation. In Section \ref{sec:compare} we extend this principle to several parameters. A special case is as follows, where $E^+(L)$ denotes the bundle of positive spectral subspaces and $S\leq T$ means that $T-S$ is positive semi-definite.

\begin{mainthm}\label{thm:compact}
Let $L,M:X\to\FS(H)$ be families of selfadjoint Fredholm operators such that $L_\lambda-M_\lambda$ is compact for all $\lambda\in X$. If $L_\lambda$ and $M_\lambda$ are invertible and $L_\lambda\leq M_\lambda$ for all $\lambda\in A$, then $E^-(L)\cap E^+(M)$ is a vector bundle of finite rank over $A$ and

\[
\sfl(L;X,A)-\sfl(M;X,A)=\delta([E^-(L)\cap E^+(M)])\in\KO^1(X,A).
\]
\end{mainthm}

For paths, bundles are replaced by their ranks, and we obtain an inequality between the spectral flows. For $(X,A)=(D^n,S^{n-1})$ and $n\geq2$ the class on the right hand side is trivial if the rank of the bundle is small, and then the spectral flows of $L$ and $M$ coincide. In Section \ref{sec:commute} we apply this to Hamiltonian systems with non-autonomous linearisation, where we generalise results from \cite{CyJaWa} for one parameter. There the spectral flow counts integers between the eigenvalues at the endpoints of a path. In several parameters these integers are weighted by bundles of eigenspaces. In Corollary \ref{cor:clifford} this leads to a criterion for bifurcation in which one only has to count integers in an interval.\\
The paper has two appendices. In Appendix \ref{app:K} we recall the facts from topological K-theory that we need, and in Appendix \ref{app:Conley} we explain Bartsch's Conley index over a space and its role in the proof of Theorem \ref{thm:bif}.

\subsection*{Related work}
The invariant $\sfl(L;X,A)$ is, strictly speaking, not new as an element of $K$-theory, although this is not immediately apparent. By Atiyah and Singer \cite[Corollary, p.~7]{AS}, the space of strongly indefinite selfadjoint Fredholm operators on a real Hilbert space classifies $\KO^1=\KO^{-7}$, see also \cite{FurutaniOtsuki}. Nicolaescu \cite{Nicolaescu} studied KO-theoretic classes of families of real selfadjoint Fredholm operators with Clifford symmetries over compact CW-complexes. He describes them by symplectic reductions of the graphs to families of finite-dimensional Lagrangian subspaces, and he also indicates a relative version \cite[Theorem 4.14, Remark 4.15]{Nicolaescu}, see also the discussion in \cite{Pej24}. Ebert \cite[Theorem 2.22]{Ebert} describes the relative groups $\KO^{*}(X,Y)$ in terms of families of Clifford-linear Fredholm operators that are invertible over $Y$, and for $\KO^1(X,Y)$ these are the families of strongly indefinite selfadjoint operators. In this sense, $\sfl(L;X,A)$ is the relative class of the family $L$. Our construction is also based on finite-dimensional reductions, but it is carried out directly for the operators by cogredient parametrices. It yields families of quadratic forms on a finite-dimensional space and a representation of $\sfl(L;X,A)$ by a vector bundle over $A$, which is what is needed in the proof of Theorem \ref{thm:bif}. We also use it for an elementary proof of the classification of strongly indefinite families by $\KO^1(X,A)$ in Section \ref{sec:class}.\\
The invariant must not be confused with the \emph{KO-valued spectral flow} of Bourne, Carey, Lesch and Rennie \cite{BCLR}. This is an invariant of paths of skew-adjoint Fredholm operators with Clifford symmetries, and it belongs to the groups $\KO_*(\R)$ of a point. It was extended to paths of operators on real Hilbert $C^*$-modules in \cite{BCDR}. Dai and Zhang \cite{DaiZhang} introduced a higher spectral flow for paths of families of Dirac operators over a compact space $B$, which belongs to $\K(B)$. Formally, this corresponds to the pair $(I\times B,\partial I\times B)$, whereas we consider contractible $X$ and arbitrary $A$. For families of paths of real pseudo-differential operators of Dirac type with Clifford symmetries, a spectral-flow-index theorem was proved by Ebert \cite[Theorem 3.18]{Ebert}. For a complex version of spectral flow over non-compact parameter spaces in KK-theory we refer to \cite{KaadLesch}.\\
In bifurcation theory, a relative class in $\K^{-1}(X,A)$ was defined for families of selfadjoint Fredholm operators on complex Hilbert spaces in \cite{WaFam}, and an invariant of multiparameter bifurcation based on its first Chern class was studied in \cite{Portaluri,PoWa}. The first Chern class belongs to $H^1$ and is determined by the spectral flow along paths. We are not aware of previous results where bifurcation for strongly indefinite functionals is obtained from higher-dimensional information. For this purpose it is essential to use real K-theory. The complexification $\KO^1(D^n,S^{n-1})\to\K^1(D^n,S^{n-1})$ vanishes if $n\equiv2,3$ mod $8$, and these are cases in which $J$ is injective.\\
For families of Fredholm operators that are not selfadjoint, the relative index bundle in $\KO^0(X,A)$ was recently studied by Skiba, Strzelecki and the author in \cite{SkiStrzWa}, where it is computed for first-order systems on the real line. One aim of that paper is an approach to multiparameter bifurcation by relative K-theory without a variational structure. The present paper treats the variational case. The invariants are related by Theorem \ref{thm:ind}, which shows in particular that the spectral flow in $\KO^1(X,A)$ contains more information than the index bundle.\\
Ghanem \cite{Ghanem} introduced a complex equivariant spectral flow for bifurcation problems with two parameters and a symmetry group $S^1\times\Gamma$. It is a virtual representation that consists of the winding numbers of complex eigenvalues of the linearisation around an isolated critical parameter, and it is applied to families that are not variational. In contrast, we consider selfadjoint operators, whose eigenvalues are real, and the information is contained in the bundles of eigenspaces and not in the eigenvalues themselves.


\section{Finite-dimensional reductions}\label{sec:red}

\subsection*{Bundles of negative eigenspaces}
Let $V$ be a real Hilbert space of finite or infinite dimension. For an invertible selfadjoint operator $S$ on $V$ we denote by $E^-(S)$ and $E^+(S)$ its negative and positive spectral subspaces. Now let $Y$ be a compact space and let $S=\{S_y\}_{y\in Y}$ be a family of invertible selfadjoint operators on $V$ that depends continuously on $y$. The orthogonal projection onto $E^-(S_y)$ is

\[
\Pi_y=\tfrac12\bigl(I-S_y|S_y|^{-1}\bigr),\qquad|S_y|=(S_y^2)^{1/2},
\]
and so it depends continuously on $y$ as well. For $y_0\in Y$ and all $y$ in a neighbourhood of $y_0$, the operator $\Pi_y\Pi_{y_0}+(I-\Pi_y)(I-\Pi_{y_0})$ is invertible, as it is the identity for $y=y_0$, and it maps $E^-(S_{y_0})$ isomorphically onto $E^-(S_y)$. Hence, if the spaces $E^-(S_y)$ are of finite dimension, then

\[
E^-(S)=\{(y,v)\in Y\times V:v\in E^-(S_y)\}
\]
is a vector bundle over $Y$, which is a subbundle of the product $Y\times V$. This is the case if $V$ has finite dimension or if all $S_y$ are essentially positive. Accordingly, $E^+(S)$ is a vector bundle if $V$ has finite dimension, and then $E^-(S)\oplus E^+(S)=Y\times V$. If $S$ is only invertible for the parameters in a closed subset $A$, then we write $E^-(S|_A)$ for the bundle over $A$.\\
If $S$ is defined on $Y\times[0,1]$, then $E^-(S)$ is a bundle over $Y\times[0,1]$, and so its restrictions to $Y\times\{0\}$ and $Y\times\{1\}$ are isomorphic. Thus the isomorphism class of $E^-(S)$ is invariant under homotopies of invertible operators. We will use this fact throughout the paper.\\
For strongly indefinite operators the spaces $E^-(S_y)$ have infinite dimension. The corresponding bundles of Hilbert spaces are always trivial by Kuiper's theorem \cite{Kuiper}, and they do not define elements of $\KO(Y)$. This is the reason why we now pass to finite-dimensional reductions.


\subsection*{Admissible projections}
From now on, $H$ is separable and has infinite dimension. A \emph{symmetry} is a selfadjoint operator $\cJ$ on $H$ such that $\cJ^2=I$ and both eigenspaces of $\cJ$ have infinite dimension. Let $Y$ be a compact space and let

\[
T_y=\cJ+K_y,\qquad y\in Y,
\]
be a continuous family of \emph{invertible} operators, where all $K_y$ are compact and selfadjoint. If $P$ is an orthogonal projection of finite rank that commutes with $\cJ$, we set

\[
T^P_y=PT_y|_{\im P}:\im P\to\im P.
\]
We call $P$ \emph{admissible} for $T$ if

\begin{equation}\label{eq:adm}
2\|(I-P)K_y\|<\|T_y^{-1}\|^{-1}\qquad\text{for all }y\in Y.
\end{equation}
This condition has a simple meaning. As $T_y$ is selfadjoint, $\|T_y^{-1}\|^{-1}$ is the distance of $0$ to the spectrum of $T_y$, i.e.\ the size of the spectral gap of $T_y$ at $0$. On the other hand, $\|(I-P)K_y\|$ measures how much of $K_y$ is not seen by the finite-dimensional space $\im P$. If we replace $K_y$ by $PK_yP$, then we obtain the operator

\[
\cJ+PK_yP=T_y^P\oplus\cJ|_{\ker P},
\]
which is a finite matrix on $\im P$ and equal to the symmetry $\cJ$ on $\ker P$. We will see below that the norm of the difference to $T_y$ is at most $2\|(I-P)K_y\|$. Hence $P$ is admissible if this error is smaller than the spectral gap, so that no eigenvalue can cross $0$ when $T_y$ is deformed linearly to $T_y^P\oplus\cJ|_{\ker P}$. In this sense, the matrices $T^P_y$ contain all the topological information about the negative spectral subspaces of $T_y$ that is not already contained in $\cJ$.\\
Admissible projections always exist. Let $(P_m)_{m\in\N}$ be a sequence of orthogonal projections of finite rank that commute with $\cJ$ and converge strongly to the identity. As $\{K_y:y\in Y\}$ is a compact set of compact operators, $(I-P_m)K_y$ converges to $0$ uniformly in $y$. Hence $P_m$ is admissible for all large $m$. Moreover, a projection remains admissible if its image is enlarged. Indeed, let $P$ be admissible and let $P'$ be another orthogonal projection of finite rank that commutes with $\cJ$ and satisfies $\im P\subset\im P'$. Then $P'P=P$ and so $(I-P')(I-P)=I-P'$, which yields

\begin{equation}\label{eq:larger}
\|(I-P')K_y\|=\|(I-P')(I-P)K_y\|\leq\|(I-P)K_y\|,\qquad y\in Y.
\end{equation}
Hence \eqref{eq:adm} holds for $P'$ as well. In other words, a larger space can only see more of $K_y$. The following lemma is a version of \cite[Lemma 4]{CFP} for families, cf.\ \cite[Proposition 4.1]{PejWa}.

\begin{lemma}\label{lem:gal}
Let $P$ be admissible for $T$.
\begin{enumerate}[label=(\roman*)]
\item The operators $\cJ+(1-t)K_y+tPK_yP$ are invertible for all $y\in Y$ and $t\in[0,1]$. In particular, they are a homotopy of invertible operators from $T$ to $T^P\oplus\cJ|_{\ker P}$.
\item If $P'$ is an orthogonal projection of finite rank that commutes with $\cJ$ and satisfies $\im P\subset\im P'$, then there is an isomorphism $E^-(T^{P'})\cong E^-(T^P)\oplus\Theta^r$ of vector bundles over $Y$, where $r=\dim(E^-(\cJ)\cap\im P'\cap\ker P)$.
\end{enumerate}
\end{lemma}

\begin{proof}
We have $K_y-PK_yP=(I-P)K_y+PK_y(I-P)$. As $K_y(I-P)$ is the adjoint of $(I-P)K_y$, we obtain $\|K_y-PK_yP\|\leq2\|(I-P)K_y\|<\|T_y^{-1}\|^{-1}$, which shows (i). The same estimate holds for $P'$ by \eqref{eq:larger}, and so

\[
\cJ+(1-t)P'K_yP'+tPK_yP,\qquad t\in[0,1],
\]
is invertible, since its distance to $T_y$ is less than $\|T_y^{-1}\|^{-1}$. These operators leave $\im P'$ invariant. Their restrictions to $\im P'$ are a homotopy of invertible symmetric operators from $T^{P'}$ to $T^P\oplus\cJ|_{\im P'\cap\ker P}$. Hence $E^-(T^{P'})$ is isomorphic to the bundle of negative eigenspaces of $T^P\oplus\cJ|_{\im P'\cap\ker P}$, which is $E^-(T^P)\oplus\Theta^r$.
\end{proof}

If $P$ and $P'$ are admissible, then so is the orthogonal projection onto $\im P+\im P'$, as it commutes with $\cJ$ and its image contains $\im P$. Hence, by Lemma \ref{lem:gal} (ii), the class

\[
\mred(T):=[E^-(T^P)]\in\KO(Y)/\Z
\]
does not depend on the choice of the admissible projection $P$. Here we identify $\Z$ with the image of the injective homomorphism $\KO(\mathrm{pt})\to\KO(Y)$ that is induced by the map $Y\to\mathrm{pt}$. This is the subgroup generated by the class of the product line bundle $\Theta^1$. Note that if $Y$ is not connected, then it only contains differences of product bundles whose rank is the same on all components of $Y$.

\begin{lemma}\label{lem:mred}
Let $T=\cJ+K:Y\to\GL(H)$ be as above.

\begin{enumerate}[label=(\roman*)]
\item If $g:Y'\to Y$ is continuous and $Y'$ is compact, then $\mred(T\circ g)=g^*\mred(T)$. If $T$ is defined on $Y\times[0,1]$, then $\mred(T_{(\cdot,t)})$ does not depend on $t$.
\item If $T'=\cJ'+K':Y\to\GL(H')$ is another family of this type on a separable Hilbert space $H'$ of infinite dimension, then $\mred(T\oplus T')=\mred(T)+\mred(T')$, where the left hand side is defined by the symmetry $\cJ\oplus\cJ'$.
\item If $U$ is an orthogonal operator on $H$, then $\mred(U^*TU)=\mred(T)$, where the left hand side is defined by the symmetry $U^*\cJ U$.
\end{enumerate}
\end{lemma}

\begin{proof}
An admissible projection for $T$ is admissible for $T\circ g$, and the homotopy invariance follows from this and the homotopy invariance of $\KO$. For (ii) we note that $P\oplus P'$ is admissible for $T\oplus T'$ if the images of $P$ and $P'$ are sufficiently large, and that $E^-((T\oplus T')^{P\oplus P'})=E^-(T^P)\oplus E^-(T'^{P'})$. Finally, if $P$ is admissible for $T$, then $U^*PU$ is admissible for $U^*TU$, and $U$ induces an isomorphism from $E^-((U^*TU)^{U^*PU})$ to $E^-(T^P)$, which shows (iii).
\end{proof}


\section{The spectral flow of a family}\label{sec:def}

\subsection{Definition}
Let $\FS(H)$ be the space of bounded selfadjoint Fredholm operators on $H$. If $H$ has infinite dimension, it has three components. These are the spaces $\FS^+(H)$ and $\FS^-(H)$ of essentially positive and essentially negative operators, and the space $\FS^i(H)$ of strongly indefinite operators. Throughout, $X$ is a compact contractible Hausdorff space and $A\subset X$ is closed and non-empty.

\begin{theorem}[{\cite[Theorem 2.1]{FPR}}]\label{thm:param}
Let $L:X\to\FS^i(H)$ be continuous and let $\cJ$ be a symmetry. There is a continuous map $M:X\to\GL(H)$ such that $M_\lambda^*L_\lambda M_\lambda=\cJ+K_\lambda$ with $K_\lambda$ compact for all $\lambda\in X$.
\end{theorem}

The map $M$ is called a \emph{cogredient parametrix} of $L$ with respect to $\cJ$. As before, $i:A\to X$ denotes the inclusion, and $i^*\KO(X)=\Z\subset\KO(A)$ as $X$ is contractible. Moreover, $\KO^1(X)=\KO^{-7}(\mathrm{pt})=0$, see Appendix \ref{app:K} for this and other facts from K-theory. The exact sequence

\[
\KO(X)\xrightarrow{\;i^*\;}\KO(A)\xrightarrow{\;\delta\;}\KO^1(X,A)\to\KO^1(X)=0
\]
shows that $\delta$ is surjective, and that it induces an isomorphism

\begin{equation}\label{eq:delta}
\KO(A)/\Z=\KO(A)/i^*\KO(X)\cong\KO^1(X,A).
\end{equation}
In particular, $\delta$ is defined on the classes $\mred(T)\in\KO(A)/\Z$ from Section \ref{sec:red}.

\begin{definition}\label{def:sf}
Let $L:X\to\FS^i(H)$ be continuous and $L_\lambda$ invertible for $\lambda\in A$. The \emph{spectral flow} of $L$ is

\[
\sfl(L;X,A)=\delta\bigl(\mred\bigl((M^*LM)|_A\bigr)\bigr)=\delta\bigl(\bigl[E^-\bigl(P(M^*LM)P|_{\im P}\bigr)\bigr]\bigr)\in\KO^1(X,A),
\]
where $M$ is a parametrix of $L$ with respect to a symmetry $\cJ$, and $P$ is admissible for $(M^*LM)|_A$.
\end{definition}

To show that the spectral flow is well-defined, we need the following lemma, in which it is essential that the transformations $N_\lambda$ are defined on all of $X$ and not only on $A$.

\begin{lemma}\label{lem:trans}
Let $T=\cJ+K:A\to\GL(H)$ be a continuous family with $K_\lambda$ compact and selfadjoint for all $\lambda\in A$. Let $N:X\to\GL(H)$ be continuous and such that $N_\lambda^*\cJ N_\lambda-\cJ$ is compact for all $\lambda\in X$. Then $\mred((N|_A)^*\,T\,N|_A)=\mred(T)$.
\end{lemma}
\begin{proof}
Let $G$ be the set of all $W\in\GL(H\oplus H)$ such that $W^*(\cJ\oplus\cJ)W-\cJ\oplus\cJ$ is compact. This is a group, which contains the rotations

\[
R_t=\begin{pmatrix}\cos(\pi t/2)&-\sin(\pi t/2)\\\sin(\pi t/2)&\cos(\pi t/2)\end{pmatrix},\qquad t\in[0,1],
\]
and the operators $N_\lambda\oplus I$, $\lambda\in X$. Hence

\[
W_{\lambda,t}=(N_\lambda\oplus I)\,R_t\,(N_\lambda^{-1}\oplus I)\,R_t^{-1}
\]
belongs to $G$ for all $\lambda\in X$ and $t\in[0,1]$, and $W_{\lambda,0}=I$, $W_{\lambda,1}=N_\lambda\oplus N_\lambda^{-1}$. Consequently, $W_{\lambda,t}^*(T_\lambda\oplus\cJ)W_{\lambda,t}$, $\lambda\in A$, is a homotopy of invertible compact perturbations of $\cJ\oplus\cJ$, and by Lemma \ref{lem:mred} (i) and (ii)

\begin{equation}\label{eq:white}
\mred(T)+\mred(\cJ)=\mred\bigl((N|_A)^*TN|_A\bigr)+\mred(S|_A),\qquad S_\lambda=(N_\lambda^{-1})^*\cJ N_\lambda^{-1}.
\end{equation}
Clearly $\mred(\cJ)=0$. The family $S$ consists of invertible compact perturbations of $\cJ$, and it is defined on all of $X$. As $X$ is contractible, $\mred(S)\in\KO(X)/\Z=0$, and so $\mred(S|_A)=0$ by Lemma \ref{lem:mred} (i). Hence the assertion follows from \eqref{eq:white}.
\end{proof}

\begin{proposition}\label{prop:well}
The spectral flow does not depend on $\cJ$, $M$ and $P$.
\end{proposition}

\begin{proof}
The independence of $P$ was shown in Section \ref{sec:red}. Let $M'$ be a parametrix with respect to a symmetry $\cJ'$. As $H$ is separable, there is an orthogonal operator $U$ such that $\cJ'=U^*\cJ U$. Then $M'U^*$ is a parametrix of $L$ with respect to $\cJ$, and it defines the same class as $M'$ by Lemma \ref{lem:mred} (iii). Therefore we can assume that $\cJ'=\cJ$. Let $M^*LM=\cJ+K$ and $M'^*LM'=\cJ+K'$. For $N=M^{-1}M':X\to\GL(H)$ we have $N^*(\cJ+K)N=\cJ+K'$. Hence $N_\lambda^*\cJ N_\lambda-\cJ=K'_\lambda-N_\lambda^*K_\lambda N_\lambda$ is compact for all $\lambda\in X$, and the claim follows from Lemma \ref{lem:trans} for $T=(\cJ+K)|_A$.
\end{proof}

The group $\KO^1(X,A)$ does not involve a base point, and it is functorial for all maps of pairs. For computations and for the bifurcation theorem, however, it is convenient to represent the spectral flow by bundles over $A$. If $E$ is a vector bundle over $A$, then in proofs and computations we often write

\[
\sfl(L;X,A)=[E]\in\KO(A)/i^*\KO(X)\qquad\text{instead of}\qquad\sfl(L;X,A)=\delta([E])\in\KO^1(X,A),
\]
which is justified by \eqref{eq:delta}.

\begin{remark}\label{rem:path}
For $X=[a,b]$ and $A=\{a,b\}$ we have $\KO(A)/i^*\KO(X)=\Z^2/\Z(1,1)\cong\Z$ by $(k,l)\mapsto k-l$. Under this isomorphism, $\sfl(L;X,A)$ is the difference of the Morse indices of $P(M_a^*L_aM_a)P|_{\im P}$ and $P(M_b^*L_bM_b)P|_{\im P}$. This is the spectral flow of the path $L$ by \cite[Proposition 4.1]{PejWa}.
\end{remark}

If we want to avoid the quotient, we have to choose a base point $\lambda_0\in A$. For $x\in\KO(A)$ and $\lambda\in A$ let $x(\lambda)\in\KO(\{\lambda\})=\Z$ be the restriction of $x$ to $\lambda$, which is the rank of $x$ at $\lambda$, i.e.\ $x(\lambda)=\dim E_\lambda-\dim F_\lambda$ for $x=[E]-[F]$. The map $\KO(A)\to\Z$, $x\mapsto x(\lambda)$, is a homomorphism, as it is induced by the inclusion of $\{\lambda\}$ into $A$. We denote its kernel for $\lambda=\lambda_0$ by

\[
\rKO(A,\lambda_0)=\{x\in\KO(A):x(\lambda_0)=0\},
\]
and write $\rKO(A)$ if the base point is fixed. The following lemma explains to what extent the choice of $\lambda_0$ matters.

\begin{lemma}\label{lem:base}
Let $L$ be as in Definition \ref{def:sf} and let $E$ be a vector bundle over $A$ such that $\sfl(L;X,A)=\delta([E])$.

\begin{enumerate}[label=(\roman*)]
\item For every $\lambda_0\in A$ the restriction $\delta:\rKO(A,\lambda_0)\to\KO^1(X,A)$ is an isomorphism, and the element of $\rKO(A,\lambda_0)$ that corresponds to $\sfl(L;X,A)$ is
\[
x_{\lambda_0}=[E]-[\Theta^{r}],\qquad r=\dim E_{\lambda_0}.
\]
\item If $\lambda_1\in A$ is another base point, then $x_{\lambda_1}=x_{\lambda_0}-k[\Theta^1]$, where
\[
k=x_{\lambda_0}(\lambda_1)=\dim E_{\lambda_1}-\dim E_{\lambda_0}\in\Z .
\]
This integer is the ordinary spectral flow of $L$ along any path in $X$ from $\lambda_1$ to $\lambda_0$.
\item If $\lambda_0$ and $\lambda_1$ belong to the same component of $A$, then $x_{\lambda_1}=x_{\lambda_0}$. In particular, $x_{\lambda_0}\in\KO(A)$ does not depend on $\lambda_0$ if $A$ is connected.
\end{enumerate}
\end{lemma}

\begin{proof}
As $x\mapsto x(\lambda_0)$ is a homomorphism and $[\Theta^1](\lambda_0)=1$, we have $\KO(A)=\rKO(A,\lambda_0)\oplus\Z$, where $\Z$ is generated by $[\Theta^1]$. This summand is the kernel $i^*\KO(X)$ of the surjective homomorphism $\delta$, which shows the first part of (i). Moreover, $x_{\lambda_0}(\lambda_0)=0$ and $\delta(x_{\lambda_0})=\delta([E])$.\\
The formula in (ii) follows from the definition of $x_{\lambda_0}$ and $x_{\lambda_1}$, as $x_{\lambda_0}(\lambda_1)=\dim E_{\lambda_1}-r$. By (i), $x_{\lambda_0}$ and hence $k$ do not depend on the choice of $E$, so that we can take $E=E^-(P(M^*LM)P|_{\im P})$ as in Definition \ref{def:sf}. Let $\gamma:[0,1]\to X$ be a path from $\lambda_1$ to $\lambda_0$. Then $M\circ\gamma$ is a parametrix of $L\circ\gamma$ and $P$ is admissible at the endpoints. Thus the spectral flow of $L\circ\gamma$ is the difference $\dim E_{\gamma(0)}-\dim E_{\gamma(1)}=k$, see Remark \ref{rem:path}.\\
Finally, the rank of $E$ is locally constant, and so $k=0$ in (iii).
\end{proof}

Thus the spectral flow itself is independent of the base point, which only selects a representative in $\KO(A)$ of the class in $\KO(A)/\Z$. For $X=[a,b]$ and $A=\{a,b\}$ the elements of $\rKO(A,b)$ are given by their rank at $a$, and we obtain the isomorphism in Remark \ref{rem:path}. If we choose $a$ instead of $b$, then the sign changes. Hence for paths the base point corresponds to the sign convention for the spectral flow.\\
From now on we fix $\lambda_0\in A$ and use the identifications

\[
\KO^1(X,A)\cong\KO(A)/i^*\KO(X)\cong\rKO(A).
\]
If $g:(Y,B)\to(X,A)$ is a map of pairs as in Proposition \ref{prop:prop} below, then the last identification is compatible with $g^*$ if $g$ maps the base point of $B$ to $\lambda_0$, and otherwise up to the integer in Lemma \ref{lem:base} (ii). For the first two groups no such condition is needed. We have

\[
\KO^1(D^n,S^{n-1})\cong\begin{cases}\Z,&n=1,\\\rKO(S^{n-1})\cong\pi_{n-1}(BO),&n\geq2,\end{cases}
\]
and for $n\geq2$ the base point is irrelevant by Lemma \ref{lem:base} (iii).\\
As in \cite{FPR,PejWa} we extend the definition to arbitrary families $L:X\to\FS(H)$, where $H$ is now a real separable Hilbert space of finite or infinite dimension. Let $H_0$ be a separable Hilbert space of infinite dimension and set

\begin{equation}\label{eq:hat}
\widehat H=H_0\oplus H\oplus H_0,\qquad\widehat L_\lambda(w,u,v)=(w,L_\lambda u,-v),\qquad\sfl(L;X,A):=\sfl(\widehat L;X,A).
\end{equation}
This does not depend on the choice of $H_0$, as all such spaces are isometric and the class $\mred$ is invariant under isometries as in Lemma \ref{lem:mred} (iii). By Proposition \ref{prop:prop} (i) and (iv) below, this is consistent with Definition \ref{def:sf}. By applying it to $\widehat L$, we see that Lemma \ref{lem:base} also holds for these families.


\subsection{Properties of the family spectral flow}
The following proposition collects the basic properties of the spectral flow. The properties (i), (iii), (iv) and (v) are the direct analogues of the ones for paths in \cite[Propositions 3.1, 3.6, 3.5 and 3.2]{FPR}, and (vi) corresponds to the fact that the spectral flow of a path in finite dimensions is the difference of the Morse indices at the endpoints, see \cite[Proposition 3.9]{FPR}. The naturality (ii) is specific to several parameters, and it will be used throughout the paper. The additivity under concatenation \cite[Proposition 3.4]{FPR} is generalised in Proposition \ref{prop:add} below.

\begin{proposition}\label{prop:prop}
Let $L:X\to\FS(H)$ be invertible on $A$.
\begin{enumerate}[label=(\roman*)]
\item (Normalisation) If $L_\lambda$ is invertible for all $\lambda\in X$, then $\sfl(L;X,A)=0$.
\item (Naturality) If $(Y,B)$ is a compact pair with $Y$ contractible, $B\neq\emptyset$, and $g:(Y,B)\to(X,A)$ is continuous, then $\sfl(L\circ g;Y,B)=g^*\sfl(L;X,A)$.
\item (Homotopy) If $h:[0,1]\times X\to\FS(H)$ is continuous and $h(t,\lambda)$ is invertible for all $t\in[0,1]$, $\lambda\in A$, then $\sfl(h_0;X,A)=\sfl(h_1;X,A)$.
\item (Direct sums) $\sfl(L_1\oplus L_2;X,A)=\sfl(L_1;X,A)+\sfl(L_2;X,A)$.
\item (Cogredience) $\sfl(N^*LN;X,A)=\sfl(L;X,A)$ for every continuous $N:X\to\GL(H)$.
\item (Finite dimensions) If $\dim H<\infty$, then $\sfl(L;X,A)=\delta([E^-(L|_A)])$, where, as in Section \ref{sec:red}, $E^-(L|_A)$ is the vector bundle over $A$ whose fibre over $\lambda$ is the negative spectral subspace $E^-(L_\lambda)$.
\end{enumerate}
\end{proposition}

\begin{proof}
We first show (i)--(v) under the assumption that all families are strongly indefinite. Let $M$ be a parametrix of $L$.\\
(i) If $L$ is invertible on $X$, then $M^*LM$ is a family of invertible operators on all of $X$, and so $\mred(M^*LM)\in\KO(X)/\Z$ is defined. This group is trivial as $X$ is contractible. By Lemma \ref{lem:mred} (i), $\mred((M^*LM)|_A)$ is the restriction of $\mred(M^*LM)$ to $A$, and hence it vanishes.\\
(ii) The family $M\circ g:Y\to\GL(H)$ is a parametrix of $L\circ g$. By Lemma \ref{lem:mred} (i) and the naturality of $\delta$, we obtain

\[
\sfl(L\circ g;Y,B)=\delta\bigl(\mred((M^*LM)|_A\circ g|_B)\bigr)=\delta\bigl((g|_B)^*\mred((M^*LM)|_A)\bigr)=g^*\sfl(L;X,A).
\]

(iii) The space $[0,1]\times X$ is compact and contractible, and $h$ is invertible on $[0,1]\times A$. Hence

\[
\sigma=\sfl(h;[0,1]\times X,[0,1]\times A)\in\KO^1([0,1]\times X,[0,1]\times A)
\]
is defined. For $t\in[0,1]$ we consider the map of pairs

\[
j_t:(X,A)\to([0,1]\times X,[0,1]\times A),\qquad j_t(\lambda)=(t,\lambda).
\]
As $h\circ j_t=h_t$, it follows from (ii) that $\sfl(h_t;X,A)=j_t^*\sigma$. Now $j_t$, $t\in[0,1]$, is a homotopy of maps of pairs from $j_0$ to $j_1$, and so $j_0^*=j_1^*$ by the homotopy invariance of $\KO^1$. Therefore $\sfl(h_0;X,A)=j_0^*\sigma=j_1^*\sigma=\sfl(h_1;X,A)$.\\
(iv) If $M_1$ and $M_2$ are parametrices of $L_1$ and $L_2$ with respect to $\cJ_1$ and $\cJ_2$, then $M_1\oplus M_2$ is a parametrix of $L_1\oplus L_2$ with respect to $\cJ_1\oplus\cJ_2$. Hence the assertion follows from Lemma \ref{lem:mred} (ii), as $\delta$ is a homomorphism.\\
(v) We have $(N^{-1}M)^*(N^*LN)(N^{-1}M)=M^*LM$. Hence $N^{-1}M$ is a parametrix of $N^*LN$, and both families have the same spectral flow by definition.\\
It follows from (i) and (iv) that \eqref{eq:hat} is consistent with Definition \ref{def:sf}. Indeed, if $L$ is strongly indefinite, then $\widehat L$ is, up to a permutation of the summands, the direct sum of $L$ and the constant family $I\oplus(-I)$ on $H_0\oplus H_0$, whose spectral flow vanishes.\\
Let now $L$ be a general family. We obtain (i), (ii), (iii) and (v) by applying them to $\widehat L$, since $\widehat L$ is invertible where $L$ is, and since

\[
\widehat{L\circ g}=\widehat L\circ g,\qquad(\widehat h)_t=\widehat{h_t},\qquad\widehat{N^*LN}=\widehat N^*\widehat L\,\widehat N\quad\text{for }\widehat N=I\oplus N\oplus I .
\]
For (iv) we note that $\widehat L_1\oplus\widehat L_2$ is, up to a permutation of the summands, the direct sum of $\widehat{L_1\oplus L_2}$ and the constant family $I\oplus(-I)$ on $H_0\oplus H_0$. Hence the assertion follows from (i) and (iv) for strongly indefinite families.\\
Finally, let $\dim H<\infty$. Then $\widehat L=\cJ+K$ for the symmetry $\cJ=I\oplus I\oplus(-I)$ and $K=0\oplus(L-I)\oplus0$, which has finite rank, so that the constant map $I$ is a parametrix of $\widehat L$. The projection $P=0\oplus I\oplus0$ onto $H$ commutes with $\cJ$, and it is admissible as $(I-P)K=0$. Since $P\widehat LP|_{\im P}=L$, this shows (vi).
\end{proof}

\begin{corollary}\label{cor:reduce}
Suppose that $H=V\oplus V^\perp$ reduces $L_\lambda$ for all $\lambda\in X$, where $\dim V<\infty$, and that $L_\lambda|_{V^\perp}$ is invertible for all $\lambda\in X$. Then $\sfl(L;X,A)=\delta([E^-(L|_V)])$, where $E^-(L|_V)$ is the bundle over $A$ of negative eigenspaces of $L_\lambda|_V$.
\end{corollary}
\begin{proof}
By (iv) and (i) of Proposition \ref{prop:prop}, $\sfl(L;X,A)=\sfl(L|_V;X,A)+\sfl(L|_{V^\perp};X,A)=\sfl(L|_V;X,A)$, and the assertion follows from (vi).
\end{proof}

For paths the spectral flow is additive under concatenation. This is the case $n=1$ of the following result, where we set $\Sigma(L)=\{\lambda\in X:L_\lambda\text{ is not invertible}\}$.

\begin{proposition}\label{prop:add}
Let $n\geq1$, let $L:D^n\to\FS(H)$ be invertible on $S^{n-1}$, and let $B_1,\dots,B_r\subset D^n\setminus S^{n-1}$ be disjoint closed Euclidean balls such that $\Sigma(L)$ is contained in the union of their interiors. Let $\mu_j$ and $\rho_j$ be the centre and the radius of $B_j$, and let

\[
\theta_j:(D^n,S^{n-1})\to(B_j,\partial B_j),\qquad\theta_j(x)=\mu_j+\rho_jx.
\]
Then
\begin{equation}\label{eq:addclaim}
\sfl(L;D^n,S^{n-1})=\sum_{j=1}^r\theta_j^*\,\sfl(L|_{B_j};B_j,\partial B_j)\in\KO^1(D^n,S^{n-1}).
\end{equation}
\end{proposition}

\begin{proof}
Let $W\subset D^n$ be the complement of the union of the interiors of the balls $B_j$. As $L_\lambda$ is invertible for $\lambda\in W$, the class $s=\sfl(L;D^n,W)\in\KO^1(D^n,W)$ is defined. For the inclusions $\kappa:(D^n,S^{n-1})\to(D^n,W)$ and $\iota_j:(B_j,\partial B_j)\to(D^n,W)$ we have by Proposition \ref{prop:prop} (ii)

\[
\kappa^*s=\sfl(L;D^n,S^{n-1}),\qquad\iota_j^*s=\sfl(L|_{B_j};B_j,\partial B_j),\quad j=1,\dots,r.
\]
We recall that $\KO^1(X,A)=\rKO^1(X/A)$, see Appendix \ref{app:rel}. The space $D^n/W$ is the wedge of the spheres $B_j/\partial B_j$, and we denote by $p_j:D^n/W\to B_j/\partial B_j$ the projections. As $\rKO^1$ is a reduced cohomology theory, $s=\sum_jp_j^*\iota_j^*s$, and so

\[
\sfl(L;D^n,S^{n-1})=\kappa^*s=\sum_{j=1}^rc_j^*\,\sfl(L|_{B_j};B_j,\partial B_j),
\]
where $c_j:D^n/S^{n-1}\to B_j/\partial B_j$ is the identity on the interior of $B_j$ and collapses its complement to the base point. It remains to show that $c_j$ is homotopic to the homeomorphism $\bar\theta_j:D^n/S^{n-1}\to B_j/\partial B_j$ that is induced by $\theta_j$. For $t\in[0,1]$ let $B_{j,t}\subset D^n$ be the ball with centre $t\mu_j$ and radius $1-t+t\rho_j$. If we collapse the complement of its interior and rescale $B_{j,t}$ to $D^n$, then we obtain a homotopy of maps $D^n/S^{n-1}\to D^n/S^{n-1}$ from the identity to $\bar\theta_j^{-1}\circ c_j$. Hence $c_j^*=\theta_j^*$, which shows \eqref{eq:addclaim}.
\end{proof}

For $n\geq2$ all groups in \eqref{eq:addclaim} can be identified with $\rKO(S^{n-1})$, and there the choice of base points does not matter by Lemma \ref{lem:base} (iii). The proposition then says that the spectral flow of $L$ is the sum of the classes of the bundles over the small spheres $\partial B_j$, which are regarded as bundles over $S^{n-1}$ by $\theta_j$.


\subsection{Essentially positive operators and the Morse class}
If $L_\lambda$ is essentially positive, then $E^-(L_\lambda)$ has finite dimension, and for $\lambda\in A$ these spaces are the fibres of the vector bundle $E^-(L)=E^-(L|_A)$ over $A$ from Section \ref{sec:red}. We recall from the introduction how the Morse class is defined by this bundle.

\begin{definition}\label{def:morse}
Let $L:X\to\FS^+(H)$ be continuous and $L_\lambda$ invertible for $\lambda\in A$, and let $\lambda_0\in A$ be the base point. The \emph{Morse class} of $L$ is
\[
\mM(L)=[E^-(L)]-[\Theta^r]\in\rKO(A),\qquad r=\dim E^-(L_{\lambda_0}).
\]
\end{definition}

The number $r$ is the Morse index of $L_{\lambda_0}$. As $E^-(L)$ and $\Theta^r$ have the same rank at $\lambda_0$, the class $\mM(L)$ indeed belongs to the kernel $\rKO(A)$ of $\KO(A)\to\KO(\{\lambda_0\})$. Its dependence on $\lambda_0$ is as in Lemma \ref{lem:base}, i.e.\ $\delta(\mM(L))=\delta([E^-(L)])\in\KO^1(X,A)$ does not depend on $\lambda_0$, and $\mM(L)$ itself does not depend on $\lambda_0$ if $A$ is connected. For example, if $X=[a,b]$, $A=\{a,b\}$ and $\lambda_0=b$, then $\rKO(A)\cong\Z$ and $\mM(L)$ is the difference $\dim E^-(L_a)-\dim E^-(L_b)$ of the Morse indices at the endpoints. If $A$ is connected, then the Morse index is constant on $A$, and $\mM(L)$ measures to what extent the bundle $E^-(L)$ is stably non-trivial. Theorem \ref{thm:morse} says that $\mM(L)$ is the spectral flow of $L$.

\begin{proof}[Proof of Theorem \ref{thm:morse}]
We first construct a parametrix as in \cite[Proposition 1]{CFP}, where paths of essentially positive operators are considered. For this we show that there are continuous families of positive definite operators $S_\lambda$ and compact selfadjoint operators $C_\lambda$ such that $L_\lambda=S_\lambda+C_\lambda$, $\lambda\in X$. For $\lambda'\in X$ there is a finite rank operator $C^0$ such that $L_{\lambda'}-C^0$ is positive definite, and then $L_\lambda-C^0$ is positive definite for $\lambda$ in a neighbourhood of $\lambda'$. As $X$ is compact and the set of positive definite operators is convex, the claim follows by a partition of unity.\\
For $M_\lambda=S_\lambda^{-1/2}$ we have $M_\lambda^*L_\lambda M_\lambda=I+K_\lambda$ with $K_\lambda$ compact. Hence $\widehat M=I\oplus M\oplus I$ is a parametrix of $\widehat L$ with respect to $\cJ=I\oplus I\oplus(-I)$. Let $Q$ be an orthogonal projection of finite rank on $H$ such that $P=0\oplus Q\oplus0$ is admissible for $\widehat M^*\widehat L\widehat M|_A$. Then $\sfl(L;X,A)=[E^-((I+K)^Q|_A)]$, where $(I+K)^Q=Q(I+K)Q|_{\im Q}$. By Lemma \ref{lem:gal} (i), restricted to the second summand of $\widehat H$, there is a homotopy of invertible essentially positive operators from $(I+K)|_A$ to $(I+K)^Q|_A\oplus I|_{\ker Q}$. Therefore $E^-((I+K)^Q|_A)\cong E^-(M^*LM|_A)$.\\
Finally, $M_{\lambda,t}=(1-t)M_\lambda+tI$ is invertible for $t\in[0,1]$, and $E^-(M_{\lambda,t}^*L_\lambda M_{\lambda,t})$, $(\lambda,t)\in A\times[0,1]$, is a vector bundle over $A\times[0,1]$. Hence $E^-(M^*LM)\cong E^-(L)$ over $A$, and $\sfl(L;X,A)=\delta([E^-(L)])$, which corresponds to $\mM(L)$ in $\rKO(A)$ by Lemma \ref{lem:base} (i). The second assertion is Theorem \ref{thm:bif}, which is proved in Section \ref{sec:bif}.
\end{proof}

Theorem \ref{thm:morse} and Proposition \ref{prop:prop} show in particular that the Morse class is invariant under homotopies that are invertible on $A$, additive and natural, and that it vanishes if $L$ is invertible on $X$. For families in $\FS^+(H)$ it only depends on $L|_A$, since $\FS^+(H)$ is convex. In contrast, $\sfl(L;X,A)$ depends on the whole family if $L$ is strongly indefinite. For essentially negative operators, $\sfl(L;X,A)=-\mM(-L)$.


\section{Bifurcation}\label{sec:bif}

\subsection{The \texorpdfstring{$J$}{J}-homomorphism}\label{sec:J}
Let $\JO(A)$ be the quotient of $\KO(A)$ by the subgroup generated by the elements $[E]-[F]$ such that $E\oplus\Theta^m$ and $F\oplus\Theta^m$ have fibre homotopy equivalent sphere bundles for some $m\geq0$, and let $J:\KO(A)\to\JO(A)$ be the projection. We recall the homomorphism $\KO(A)\to\Z$, $x\mapsto x(\lambda_0)$, which was introduced before Lemma \ref{lem:base} and assigns to $x$ its rank at the base point. As fibre homotopy equivalent sphere bundles have fibres of the same dimension, it is also defined on $\JO(A)$, and we denote by $\rJO(A)$ its kernel. Then $\JO(A)=\rJO(A)\oplus\Z$, where $\Z=i^*\JO(X)$ is generated by the class of the product line bundle, and we obtain a homomorphism

\[
J:\KO^1(X,A)\cong\rKO(A)\to\rJO(A)\cong\JO(A)/i^*\JO(X).
\]
In Theorem \ref{thm:bif} it only matters whether $J(\sfl(L;X,A))$ vanishes, and this does not depend on the choice of $\lambda_0$. Indeed, if $\sfl(L;X,A)=\delta([E])$, then the last isomorphism maps $J(\sfl(L;X,A))=J([E]-[\Theta^r])$ to the class of $J([E])$, and so

\begin{equation}\label{eq:Jbase}
J(\sfl(L;X,A))=0\quad\Longleftrightarrow\quad J([E])\in i^*\JO(X),
\end{equation}
where the right hand side does not involve a base point. For $(X,A)=(D^n,S^{n-1})$ and $n\geq2$ the target is $\rJO(S^{n-1})$. By \cite{Adams}, see also Appendix \ref{app:J}, $J$ is injective on $\rKO(S^{n-1})$ if $n\equiv2,3$ mod $8$. If $n=4l+1$, the kernel of $J$ on $\rKO(S^{4l})\cong\Z$ consists of the multiples of $b_l$, the denominator of $B_{2l}/4l$, where $B_{2l}$ is the Bernoulli number. For instance, $b_1=24$.


\subsection{Proof of Theorem \ref{thm:bif}}
The proof has the same structure as the one for paths in \cite[Section 4]{PejWa}. The reductions in the first two steps are similar to that paper. We nevertheless give the details, as we need them for general compact parameter spaces, and as we have to compare vector bundles over $A$ instead of Morse indices at two points. The conclusion in the last step is different, since the ordinary Conley index does not contain the information that we need.\\
We first note that there are no bifurcation points in $A$. Indeed, let $\lambda'\in A$ and $c_0=\|L_{\lambda'}^{-1}\|^{-1}$. As $D^2f_\lambda(u)$ is continuous in $(\lambda,u)$, there is a neighbourhood of $(\lambda',0)$ in $X\times H$ on which $\|D^2f_\lambda(u)-L_{\lambda'}\|\leq c_0/2$, and which we can assume to be a product of a neighbourhood of $\lambda'$ and a ball. By the mean value theorem, $\|\nabla f_\lambda(u)-L_{\lambda'}u\|\leq\frac{c_0}2\|u\|$ on this neighbourhood, and so $\|\nabla f_\lambda(u)\|\geq\frac{c_0}2\|u\|>0$ if $u\neq0$.

\subsubsection*{Step 1: Reduction to compact perturbations of a symmetry}
We consider on $\widehat H=H_0\oplus H\oplus H_0$ the functionals
\[
\widehat f_\lambda(w,u,v)=\tfrac12\|w\|^2+f_\lambda(u)-\tfrac12\|v\|^2 .
\]
As $\nabla\widehat f_\lambda(w,u,v)=(w,\nabla f_\lambda(u),-v)$, the critical points of $\widehat f_\lambda$ are the elements $(0,u,0)$, where $u$ is a critical point of $f_\lambda$. Hence $f$ and $\widehat f$ have the same bifurcation points. The Hessian of $\widehat f_\lambda$ at $0$ is the operator $\widehat L_\lambda$ in \eqref{eq:hat}, which is strongly indefinite, and $\sfl(\widehat L;X,A)=\sfl(L;X,A)$ by definition. Thus we can assume that $L$ is strongly indefinite.\\
Let now $M:X\to\GL(H)$ be a parametrix of $L$ with respect to a symmetry $\cJ$, and set $\widetilde f_\lambda(u)=f_\lambda(M_\lambda u)$. Then

\[
\nabla\widetilde f_\lambda(u)=M_\lambda^*\nabla f_\lambda(M_\lambda u),\qquad D^2\widetilde f_\lambda(u)=M_\lambda^*\,D^2f_\lambda(M_\lambda u)\,M_\lambda,
\]
and so $\widetilde f$ is a continuous family of $C^2$-functionals. An element $u$ is a critical point of $\widetilde f_\lambda$ if and only if $M_\lambda u$ is a critical point of $f_\lambda$. As $X$ is compact, $\|M_\lambda\|$ and $\|M_\lambda^{-1}\|$ are bounded, and it follows that $f$ and $\widetilde f$ have the same bifurcation points. The Hessians of $\widetilde f$ at $0$ are $M_\lambda^*L_\lambda M_\lambda=\cJ+K_\lambda$, where $K_\lambda$ is compact. By Proposition \ref{prop:prop} (v) they have the same spectral flow as $L$. Consequently, we can assume from now on that

\[
L_\lambda=\cJ+K_\lambda,\qquad\lambda\in X,
\]
with $K_\lambda$ compact and selfadjoint. As the constant map $I$ is a parametrix in this case,

\begin{equation}\label{eq:LP}
\sfl(L;X,A)=[E^-(L^P|_A)]
\end{equation}
for every projection $P$ that is admissible for $L|_A$.

\subsubsection*{Step 2: Reduction to finite dimensions}
Let $P$ be an orthogonal projection of finite rank that commutes with $\cJ$, and set

\[
\varepsilon_P=\sup_{\lambda\in X}\|(I-P)K_\lambda\|,\qquad c=\min_{\lambda\in A}\|L_\lambda^{-1}\|^{-1}>0 .
\]
By the discussion in Section \ref{sec:red} we can choose $P$ such that

\begin{equation}\label{eq:epsP}
\varepsilon_P\leq\min\bigl\{\tfrac12,\tfrac c4\bigr\}.
\end{equation}
In particular, $P$ is admissible for $L|_A$. We write $u=y+w$ with $y\in\im P$ and $w\in\ker P$, and set

\[
L^{22}_\lambda=(I-P)L_\lambda|_{\ker P}=\cJ|_{\ker P}+(I-P)K_\lambda|_{\ker P}.
\]
As $\cJ|_{\ker P}$ is an isometry of $\ker P$ and $\varepsilon_P\leq\frac12$, these operators are invertible and

\begin{equation}\label{eq:L22}
\|(L^{22}_\lambda)^{-1}\|\leq2,\qquad\lambda\in X.
\end{equation}

\begin{lemma}\label{lem:LS}
There are $\rho,\tau>0$ and maps $g_\lambda:B_\rho(0)\subset\im P\to\ker P$, $\lambda\in X$, such that the following holds.

\begin{enumerate}[label=(\roman*)]
\item For $\|y\|<\rho$ and $\|w\|\leq\tau$ we have $(I-P)\nabla f_\lambda(y+w)=0$ if and only if $w=g_\lambda(y)$. In particular, $g_\lambda(0)=0$.
\item Each $g_\lambda$ is of class $C^1$, and $g_\lambda(y)$ and $Dg_\lambda(y)$ depend continuously on $(\lambda,y)$.
\item The functions $\bar f_\lambda(y)=f_\lambda(y+g_\lambda(y))$, $y\in B_\rho(0)$, are a continuous family of $C^2$-functions such that $\nabla\bar f_\lambda(y)=P\nabla f_\lambda(y+g_\lambda(y))$.
\item $f$ and $\bar f$ have the same bifurcation points.
\end{enumerate}
\end{lemma}

\begin{proof}
For intervals, (i)--(iii) are \cite[Lemma 4.2]{PejWa}, and the proof is the same, as it only uses the compactness of the parameter space. We include it for the convenience of the reader. We set

\[
\Phi_{\lambda,y}(w)=w-(L^{22}_\lambda)^{-1}(I-P)\nabla f_\lambda(y+w),\qquad w\in\ker P,
\]
so that the solutions of $(I-P)\nabla f_\lambda(y+w)=0$ are the fixed points of $\Phi_{\lambda,y}$. We have $\Phi_{\lambda,0}(0)=0$ and $D\Phi_{\lambda,0}(0)=0$ for all $\lambda\in X$. As $X$ is compact, we can find $\tau>0$ such that $\|D\Phi_{\lambda,y}(w)\|\leq\frac12$ for all $\lambda\in X$ and $\|y\|,\|w\|\leq\tau$, and then $\rho\in(0,\tau]$ such that $\|\Phi_{\lambda,y}(0)\|\leq\frac\tau4$ for all $\lambda\in X$ and $\|y\|<\rho$. Therefore,

\[
\|\Phi_{\lambda,y}(w)\|\leq\|\Phi_{\lambda,y}(0)\|+\tfrac12\|w\|\leq\tfrac34\tau,\qquad\|w\|\leq\tau,
\]
and so $\Phi_{\lambda,y}$ is a contraction of the closed ball of radius $\tau$ in $\ker P$ with contraction constant $\frac12$. We denote its unique fixed point by $g_\lambda(y)$, and we obtain (i). Fixed points of contractions with a common contraction constant depend continuously on parameters. Hence $g_\lambda(y)$ is continuous in $(\lambda,y)$. The derivative of $w\mapsto(I-P)\nabla f_\lambda(y+w)$ is $L^{22}_\lambda(I-D\Phi_{\lambda,y}(w))$, which is invertible for $\|y\|,\|w\|\leq\tau$. By the implicit function theorem, $g_\lambda$ is of class $C^1$ and

\begin{equation}\label{eq:Dg}
Dg_\lambda(y)=-\bigl((I-P)D^2f_\lambda(y+g_\lambda(y))|_{\ker P}\bigr)^{-1}(I-P)D^2f_\lambda(y+g_\lambda(y))|_{\im P},
\end{equation}
which is continuous in $(\lambda,y)$. This shows (ii). By (i), $\nabla f_\lambda(y+g_\lambda(y))$ belongs to $\im P$. As $Dg_\lambda(y)$ has values in $\ker P$, the chain rule yields

\[
\scal{\nabla\bar f_\lambda(y)}{\zeta}=\scal{\nabla f_\lambda(y+g_\lambda(y))}{\zeta+Dg_\lambda(y)\zeta}=\scal{P\nabla f_\lambda(y+g_\lambda(y))}{\zeta},\qquad\zeta\in\im P.
\]
The right hand side is of class $C^1$ in $y$ by (ii), and its derivative is continuous in $(\lambda,y)$. Hence (iii) is shown.\\
For (iv) let $u=y+w$ with $\|y\|<\rho$ and $\|w\|\leq\tau$. By (i) and (iii), $u$ is a critical point of $f_\lambda$ if and only if $w=g_\lambda(y)$ and $\nabla\bar f_\lambda(y)=0$. Moreover, $u=0$ if and only if $y=0$, since $g_\lambda(0)=0$. Finally, if $(\lambda_j,y_j)\to(\lambda^*,0)$, then $y_j+g_{\lambda_j}(y_j)\to0$ by the continuity of $g$, and conversely $u_j\to0$ implies that $Pu_j\to0$. Thus non-trivial critical points of $f$ and $\bar f$ that are close to $(\lambda^*,0)$ correspond to each other.
\end{proof}

Next we compute the Hessians $\ell_\lambda$ of $\bar f_\lambda$ at $0$, and we show that they define the same bundle over $A$ as the matrices $L^P_\lambda=PL_\lambda|_{\im P}$.

\begin{lemma}\label{lem:hess}
The matrices $\ell_\lambda$ are invertible for $\lambda\in A$, and $E^-(\ell|_A)\cong E^-(L^P|_A)$. Hence

\begin{equation}\label{eq:ell}
\sfl(L;X,A)=[E^-(\ell|_A)].
\end{equation}
\end{lemma}

\begin{proof}
We argue as in \cite[Proposition 4.3]{PejWa}, but we need explicit estimates, as they have to be uniform in $\lambda\in A$. By differentiating $\nabla\bar f_\lambda$ in Lemma \ref{lem:LS} (iii) at $y=0$, we get

\[
\ell_\lambda=PL_\lambda\bigl(I+Dg_\lambda(0)\bigr)|_{\im P}=L^P_\lambda+PL_\lambda Dg_\lambda(0).
\]
Since $\cJ$ commutes with $P$, we have $(I-P)L_\lambda P=(I-P)K_\lambda P$ and $PL_\lambda(I-P)=PK_\lambda(I-P)$. The norms of these operators are at most $\varepsilon_P$, as they are adjoint to each other. By \eqref{eq:Dg} and \eqref{eq:L22},

\[
Dg_\lambda(0)=-(L^{22}_\lambda)^{-1}(I-P)K_\lambda|_{\im P},\qquad\|Dg_\lambda(0)\|\leq2\varepsilon_P .
\]
As the image of $Dg_\lambda(0)$ is contained in $\ker P$, it follows from \eqref{eq:epsP} that

\[
\|\ell_\lambda-L^P_\lambda\|=\|PK_\lambda(I-P)Dg_\lambda(0)\|\leq2\varepsilon_P^2\leq\varepsilon_P\leq\tfrac c4,\qquad\lambda\in X.
\]
On the other hand, by the proof of Lemma \ref{lem:gal}, the distance of $L^P_\lambda\oplus\cJ|_{\ker P}$ to $L_\lambda$ is at most $2\varepsilon_P\leq\frac c2$. As the spectrum of $L_\lambda$ does not intersect $(-c,c)$ for $\lambda\in A$, the spectrum of $L^P_\lambda$ does not intersect $(-\frac c2,\frac c2)$. Hence the matrices

\[
(1-t)L^P_\lambda+t\ell_\lambda,\qquad t\in[0,1],\ \lambda\in A,
\]
are invertible, since their distance to $L^P_\lambda$ is at most $\frac c4$. They are a homotopy of invertible symmetric matrices from $L^P|_A$ to $\ell|_A$, and so the bundles of negative eigenspaces are isomorphic. Now \eqref{eq:ell} follows from \eqref{eq:LP}.
\end{proof}

\subsubsection*{Step 3: The Conley index over $X$}
By the previous steps, $\bar f$ is a continuous family of functions on a ball in the finite-dimensional space $\im P$, which has the same bifurcation points as $f$. Its Hessians $\ell_\lambda$ at $0$ are invertible for $\lambda\in A$, and they determine the spectral flow by \eqref{eq:ell}. It remains to show that $J(\sfl(L;X,A))=0$ if $\bar f$ does not have a bifurcation point.\\
Let us first recall the argument for $X=[a,b]$ and $A=\{a,b\}$ from \cite[Proposition 4.4]{PejWa}. If there is no bifurcation point, then $\{0\}$ is an isolated invariant set of the flow of $-\nabla\bar f_\lambda$ for every $\lambda\in[a,b]$, with an isolating neighbourhood that does not depend on $\lambda$. By the continuation principle, see \cite{Conley} and \cite[Corollary 6.8]{Salamon}, its Conley index is the same for all $\lambda$. As the Conley indices for $\lambda=a$ and $\lambda=b$ are pointed spheres of the dimensions of the Morse indices of $\ell_a$ and $\ell_b$, these Morse indices coincide, and so the spectral flow vanishes.\\
In the general case, this argument only shows that the Morse index of $\ell_\lambda$ is the same for all $\lambda\in A$, which is always true if $A$ is connected. It does not see how the spheres are twisted if $\lambda$ varies in $A$. Therefore we replace the ordinary Conley index by the Conley index over $X$ from \cite{Bartsch92}, which takes all $\lambda\in X$ into account at the same time. For this index, the continuation principle becomes the statement that the whole family of Conley indices is trivial up to fibre homotopy equivalence, see Theorem \ref{thm:contin}.\\
Assume that there is no bifurcation point. Then every $\lambda\in X$ has a neighbourhood $U_\lambda$ such that for some $\varepsilon_\lambda\in(0,\rho)$ and all $\lambda'\in U_\lambda$ there are no critical points $y\neq0$ of $\bar f_{\lambda'}$ with $\|y\|\leq\varepsilon_\lambda$. As $X$ is covered by finitely many of these neighbourhoods, there is $\varepsilon\in(0,\rho)$ such that $0$ is the only critical point of $\bar f_\lambda$ in $\overline{B_\varepsilon(0)}$ for all $\lambda\in X$.\\
We consider the flow on $X\times\im P$ which is given by the equations $\dot y=-\nabla\bar f_\lambda(y)$, where the right hand side is multiplied by a cut-off function that is $1$ on $\overline{B_\varepsilon(0)}$ and has compact support in $B_\rho(0)$. We claim that $S=X\times\{0\}$ is the maximal invariant subset of $X\times\overline{B_\varepsilon(0)}$. Let $(\lambda,y(t))$ be an orbit that stays in this set for all times. Then $\bar f_\lambda(y(t))$ is non-increasing and bounded, and so $\bar f_\lambda$ is constant on the limit sets of the orbit for $t\to\pm\infty$. These sets are non-empty and invariant, and hence they consist of critical points of $\bar f_\lambda$. Thus $y(t)\to0$ for $t\to\pm\infty$. It follows that $\bar f_\lambda(y(t))$ is constant, so that $y(t)$ is a critical point for all $t$, and thus $y(t)=0$. This shows the claim, and $S$ is an isolated invariant set.\\
The Conley index of $S$ over $X$ in the sense of \cite{Bartsch92} is a space over $X$, i.e.\ a topological space with a continuous map to $X$, whose fibres are the ordinary Conley indices. We recall its definition and the properties that we need in Appendix \ref{app:Conley}. By \eqref{eq:restr}, its restriction to $A$ is the Conley index of $A\times\{0\}$ over $A$, and we can describe it in two ways.
\begin{itemize}
\item As $X$ is compact, contractible and locally contractible, the Conley index of $S$ over $X$ is fibre homotopy equivalent to a product by Theorem \ref{thm:contin} (ii), which is \cite[Theorem 3.3]{Bartsch92}. Hence its restriction to $A$ is fibre homotopy trivial.
\item For $\lambda\in A$ the Hessian $\ell_\lambda$ is invertible, and $0$ is a hyperbolic rest point with unstable space $E^-(\ell_\lambda)$. By Proposition \ref{prop:hyp}, the Conley index of $A\times\{0\}$ over $A$ is the sphere bundle of $E^-(\ell|_A)\oplus\Theta^1$.
\end{itemize}
Consequently, the sphere bundle of $E^-(\ell|_A)\oplus\Theta^1$ is fibre homotopy trivial, cf.\ \cite[Theorem 3.4]{Bartsch92}. In particular, its fibres have the same dimension, and so $E^-(\ell|_A)$ has constant rank. By \eqref{eq:Jtriv} we obtain

\[
J([E^-(\ell|_A)])\in i^*\JO(X),
\]
and so $J(\sfl(L;X,A))=0$ by \eqref{eq:ell} and \eqref{eq:Jbase}. This contradicts our assumption. Hence there is a bifurcation point $\lambda^*\in X$, and $\lambda^*\notin A$ as we have seen above.\qed


\subsection{Consequences of Theorem \ref{thm:bif}}
In order to apply Theorem \ref{thm:bif}, we need to know when $J(\sfl(L;X,A))$ is non-trivial. We first consider the most important case $(X,A)=(D^n,S^{n-1})$, where the kernel of $J$ is known and we obtain explicit conditions on the spectral flow. By restricting to discs, this can also be used for parameter spaces that are not contractible. Afterwards we show that for general pairs $(X,A)$ bifurcation can be detected by Stiefel--Whitney classes.

\begin{corollary}\label{cor:sphere}
Let $f:D^n\times H\to\R$ be as in Theorem \ref{thm:bif} with $L_\lambda$ invertible for $\lambda\in S^{n-1}$. There is a bifurcation point if one of the following conditions holds:
\begin{enumerate}[label=(\roman*)]
\item $n\equiv2,3$ mod $8$ and $\sfl(L;D^n,S^{n-1})\ne0$,
\item $n=4l+1$ for some $l\geq1$ and $\sfl(L;D^n,S^{n-1})\in\Z$ is not divisible by $b_l$,
\item $n=1$ and $\sfl(L;D^1,S^0)\neq0$.
\end{enumerate}
\end{corollary}

\begin{remark}
Let $\Lambda$ be an arbitrary topological space and $f:\Lambda\times H\to\R$ a continuous family of $C^2$-functionals as above. If there is a map $\gamma:(D^n,S^{n-1})\to(\Lambda,\Lambda\setminus\Sigma(L))$ such that $J(\sfl(L\circ\gamma;D^n,S^{n-1}))\neq0$, then $\gamma(D^n)$ contains a bifurcation point, as we see by applying Theorem \ref{thm:bif} to the family $f_{\gamma(\cdot)}$. If $\Lambda$ is contractible, then all maps $D^n\to\Lambda$ that coincide with $\gamma$ on $S^{n-1}$ are homotopic relative to $S^{n-1}$, and so the image of each of them contains a bifurcation point by the homotopy invariance of the spectral flow. Hence the set of bifurcation points cannot be avoided when the sphere $\gamma|_{S^{n-1}}$ is filled in by a disc in $\Lambda$. For $n=1$, this is the way in which the spectral flow was applied to several-parameter families in \cite{PejWa,PoWaDIE}.
\end{remark}

\subsection*{Stiefel--Whitney classes}
It is often difficult to decide directly whether $J(\sfl(L;X,A))$ is trivial. A convenient tool are the Stiefel--Whitney classes, which we recall in Appendix \ref{app:SW}. We denote by $H^*$ \v{C}ech cohomology, which is singular cohomology for sufficiently nice spaces such as compact manifolds and CW-complexes. Every vector bundle $E$ over $A$ has classes $w_j(E)\in H^j(A;\Z_2)$, $j\geq1$, which vanish for product bundles and do not change if a product bundle is added to $E$. Hence

\[
w_j(\sfl(L;X,A)):=w_j(E)\in H^j(A;\Z_2),\qquad\text{if }\sfl(L;X,A)=\delta([E])\in\KO^1(X,A),
\]
is well-defined. By \eqref{eq:LP}, these are the Stiefel--Whitney classes of the bundle of negative eigenspaces of a finite-dimensional reduction of $L$, and if the operators $L_\lambda$ are essentially positive, then they are the classes $w_j(E^-(L))$ of the bundle $E^-(L)$ itself. The importance for bifurcation theory comes from the fact that the classes $w_j(E)$ only depend on the stable fibre homotopy type of the sphere bundle of $E$, see Proposition \ref{prop:SWJ}. Thus they are already determined by $J(\sfl(L;X,A))$.

\begin{corollary}\label{cor:SW}
Let $f$ be as in Theorem \ref{thm:bif}. If $w_j(\sfl(L;X,A))\neq0$ for some $j\geq1$, then there is a bifurcation point in $X\setminus A$.
\end{corollary}

\begin{proof}
If $J(\sfl(L;X,A))=0$, then $w_j(\sfl(L;X,A))=0$ for all $j\geq1$ by Proposition \ref{prop:SWJ}. Hence the assertion follows from Theorem \ref{thm:bif}.
\end{proof}

The first class has a simple geometric meaning. If $A$ is a CW-complex, then the class $w_1(\sfl(L;X,A))$ is non-trivial if and only if there is a loop in $A$ along which the negative eigenspaces of the finite-dimensional reduction change their orientation. Such a loop is contractible in $X$, but Corollary \ref{cor:SW} and Proposition \ref{prop:prop} (ii) show that every disc in $X$ that is bounded by the loop contains a bifurcation point. If $w_1$ vanishes, then $w_2$ is the next obstruction, and it is the relevant class for the oscillators in Theorem \ref{thm:osc}.\\
For $(X,A)=(D^n,S^{n-1})$ only the class $w_{n-1}$ can be non-trivial. By \eqref{eq:SWspheres}, it detects the generator of $\rKO(S^{n-1})$ for $n=2,3,5,9$ and vanishes for all other $n\geq2$. Hence Corollary \ref{cor:sphere} is stronger for spheres. For instance, if $n=5$, then $w_4(\sfl(L;D^5,S^4))$ is the reduction of $\sfl(L;D^5,S^4)\in\Z$ modulo $2$, whereas it is sufficient for bifurcation that this integer is not divisible by $24$. The advantage of Corollary \ref{cor:SW} is that it can be used for arbitrary subspaces $A$, for which $\JO(A)$ is usually not known.


\section{Classification and the index bundle}\label{sec:class}

\subsection{Classification of strongly indefinite families}
The following lemma will be used repeatedly throughout this section to simplify families.

\begin{lemma}\label{lem:normal}
Let $L:X\to\FS^i(H)$ be invertible on $A$ and let $\cJ$ be a symmetry. There is a $\cJ$-invariant subspace $V_0\subset H$ of finite dimension such that for every $\cJ$-invariant subspace $V\supset V_0$ of finite dimension, $L$ is homotopic to $\ell\oplus\cJ|_{V^\perp}$ for some family $\ell$ of selfadjoint operators on $V$, by a homotopy in $\FS^i(H)$ that is invertible on $A$.
\end{lemma}

\begin{proof}
Let $M$ be a parametrix of $L$ with respect to $\cJ$. As $X$ is contractible and $\GL(H)$ is connected \cite{Kuiper}, there is a homotopy $M_t$ in $\GL(H)$ with $M_0=I$ and $M_1=M$. Then $M_t^*LM_t$ is a homotopy from $L$ to $\cJ+K$ which is invertible on $A$. Let $V_0$ be the image of a projection that is admissible for $(\cJ+K)|_A$. As admissible projections commute with $\cJ$, the space $V_0$ is $\cJ$-invariant. Let now $V\supset V_0$ be as in the assertion. By \eqref{eq:larger}, the orthogonal projection $P$ onto $V$ is admissible as well, and the assertion follows from Lemma \ref{lem:gal} (i), since $\cJ+(1-t)K_\lambda+tPK_\lambda P$ is a strongly indefinite Fredholm operator for all $\lambda\in X$.
\end{proof}

The following theorem can already be deduced from known results, even when $X$ is not contractible. Indeed, by \cite[Corollary, p.~7]{AS}, $\FS^i(H)$ is a classifying space for $\KO^1$, and the space of invertible strongly indefinite operators is contractible; see \cite[Lemma 2.8, Theorem 2.22]{Ebert} and also \cite[Remark 4.15]{Nicolaescu}. Our approach via finite-dimensional reductions nevertheless yields a direct and elementary proof.

\begin{theorem}\label{thm:class}
Let $X$ be a compact contractible Hausdorff space and let $A\subset X$ be closed and non-empty. The spectral flow induces a bijection between the homotopy classes of maps of pairs $(X,A)\to(\FS^i(H),\FS^i(H)\cap\GL(H))$ and $\KO^1(X,A)$.
\end{theorem}
\begin{proof}
\emph{Surjectivity.} By \eqref{eq:delta} every element of $\KO^1(X,A)$ is represented by a vector bundle $E$ over $A$, which we may assume to be a subbundle of $A\times\R^N$. Let $\ell_\lambda$, $\lambda\in A$, be the reflection of $\R^N$ that is $-1$ on $E_\lambda$ and $1$ on $E_\lambda^\perp$. By Tietze's theorem, $\ell$ extends to a continuous family of symmetric matrices on $X$. Let $V\subset H$ be any subspace of dimension $N$, which we identify with $\R^N$ by the choice of an orthonormal basis, and let $\cJ_1$ be a symmetry on the infinite-dimensional space $V^\perp$. Then $L_\lambda=\ell_\lambda\oplus\cJ_1$ is a strongly indefinite Fredholm operator on $H=V\oplus V^\perp$ which is invertible for $\lambda\in A$, and $\sfl(L;X,A)=\delta([E])$ by Corollary \ref{cor:reduce}.\\
\emph{Injectivity.} Let $L$ and $L'$ have the same spectral flow. By Lemma \ref{lem:normal} we can assume that $L=\ell\oplus\cJ|_{V^\perp}$ and $L'=\ell'\oplus\cJ|_{V'^\perp}$ for $\cJ$-invariant subspaces $V$ and $V'$ of finite dimension. By Corollary \ref{cor:reduce}, $[E^-(\ell)]-[E^-(\ell')]\in\Z\subset\KO(A)$. If we enlarge $V$ by eigenvectors of $\cJ$ for the eigenvalues $-1$ and $1$, then we add a product bundle to $E^-(\ell)$ and to its complement, respectively. The same applies to $V'$. As $[E^-(\ell)]-[E^-(\ell')]\in\Z$, the bundles $E^-(\ell)$ and $E^-(\ell')$ become isomorphic if we add suitable, possibly different, numbers of eigenvectors for the eigenvalue $-1$ to $V$ and $V'$. Afterwards, we can achieve that $\dim V=\dim V'$ by adding eigenvectors for the eigenvalue $1$, which does not change $E^-(\ell)$ and $E^-(\ell')$. Let $U$ be an orthogonal operator on $H$ that maps $V$ to $V'$ and satisfies $U^*\cJ U=\cJ$ on $V^\perp$. As the orthogonal group of $H$ is connected, $L'$ is homotopic to $U^*L'U$. Consequently, we can assume in addition that $V=V'$.\\
Let $V_2\subset V^\perp$ be spanned by $\dim V$ orthonormal eigenvectors of $\cJ$ for the eigenvalue $1$. If we replace $V$ by $V\oplus V_2$, then $\ell$ and $\ell'$ are replaced by $\ell\oplus I$ and $\ell'\oplus I$, and the bundles $E^-(\ell)$ and $E^-(\ell')$ do not change. As $V_2\cong V$, it follows from Lemma \ref{lem:subbundle} that these bundles are now homotopic as subbundles of $A\times(V\oplus V_2)$. We denote $V\oplus V_2$ by $V$ again. If $P_\lambda$ denotes the orthogonal projection onto $E^-(\ell_\lambda)$, then $(1-t)\ell_\lambda+t(I-2P_\lambda)$ is a homotopy of invertible operators from $\ell|_A$ to the family of reflections $I-2P$, and the same applies to $\ell'$. As the bundles $E^-(\ell)$ and $E^-(\ell')$ are homotopic, so are the corresponding reflections. Thus $\ell|_A$ and $\ell'|_A$ are homotopic in the invertible selfadjoint operators on $V$. Since the space of all selfadjoint operators on $V$ is convex, this homotopy extends to a homotopy between $\ell$ and $\ell'$ on $X$. By taking the direct sum with $\cJ|_{V^\perp}$, we obtain a homotopy in $\FS^i(H)$ that is invertible on $A$, which finally shows that $L$ and $L'$ are homotopic as maps of pairs and ends the proof.
\end{proof}


\subsection{The index bundle}
Let $\Phi_0(H)$ be the space of Fredholm operators of index $0$ and let $T:X\to\Phi_0(H)$ be continuous. As $X$ is compact, there is a subspace $V\subset H$ of finite dimension such that $\im T_\lambda+V=H$ for all $\lambda\in X$. Then the spaces $T_\lambda^{-1}(V)$ are the fibres of a vector bundle $E(T,V)$ over $X$, and the \emph{index bundle} of Atiyah and J\"anich is

\[
\ind(T)=[E(T,V)]-[\Theta(V)]\in\KO(X),\qquad\Theta(V)=X\times V,
\]
which does not depend on the choice of $V$, see \cite{AtiyahK}, \cite{indbundleIch}.\\
If $T_\lambda$ is invertible for $\lambda\in A$, then there is a refinement of the index bundle in $\KO^0(X,A)$, see also \cite{SkiStrzWa}. We recall that the elements of $\KO^0(X,A)$ can be described by triples $(E,F,\varphi)$, where $E$ and $F$ are bundles over $X$ and $\varphi:E|_A\to F|_A$ is an isomorphism. They define classes $[E,F,\varphi]\in\KO^0(X,A)$, which are additive, invariant under homotopies of $\varphi$, and trivial if $\varphi$ extends to an isomorphism on $X$. The image of $[E,F,\varphi]$ in $\KO(X)$ is $[E]-[F]$. As $T_\lambda:T_\lambda^{-1}(V)\to V$ is an isomorphism for $\lambda\in A$, we can set

\[
\ind(T)=[E(T,V),\Theta(V),T|_A]\in\KO^0(X,A).
\]
This class is invariant under homotopies in $\Phi_0(H)$ that are invertible on $A$. Hence it is also invariant under multiplication by families $X\to\GL(H)$, since these are homotopic to the constant family $I$, as $X$ is contractible and $\GL(H)$ is connected.\\
We now consider the exact sequence of the pair $(X,A)$. As $\KO(X)\to\KO(A)$ is injective, it gives an isomorphism

\begin{equation}\label{eq:delta2}
\delta:\KO^{-1}(A)/i^*\KO^{-1}(X)\to\KO^0(X,A).
\end{equation}
We recall from Appendix \ref{app:clutch} that a map $\alpha:A\to\GL(k,\R)$ defines a class $[\alpha]=[E_\alpha]-[\Theta^k]\in\KO^{-1}(A)$, where $E_\alpha$ is the bundle over $A\times S^1$ that is obtained by clutching $\Theta^k$ by means of $\alpha$. In terms of triples, $\delta[\alpha]=[\Theta^k,\Theta^k,\alpha]$ up to a sign which depends on conventions. Let now $H=V\oplus V^\perp$ with $\dim V<\infty$, and let $T=\alpha\oplus I$ for a family $\alpha$ of operators on $V$ that is invertible on $A$. Then $\im T_\lambda+V=H$ and $T_\lambda^{-1}(V)=V$ for all $\lambda\in X$, and we obtain

\begin{equation}\label{eq:indalpha}
\ind(\alpha\oplus I)=[\Theta(V),\Theta(V),\alpha|_A]=\pm\delta[\alpha|_A].
\end{equation}
Finally, we recall that $\eta=[\mathcal M]-1\in\rKO(S^1)=\KO^{-1}(\mathrm{pt})\cong\Z_2$, where $\mathcal M$ is the M\"obius bundle over $S^1$.

\begin{proof}[Proof of Theorem \ref{thm:ind}]
\emph{Step 1: Reduction to reflections.} By \eqref{eq:hat} we can assume that $L$ is strongly indefinite, as adding the constant invertible operators $I$ and $-I$ does not change the index bundle. Note that $L_\lambda\in\Phi_0(H)$, as selfadjoint Fredholm operators have index $0$. Let $\cJ$ be a symmetry on $H$. Both sides of the assertion are invariant under homotopies in $\FS^i(H)$ that are invertible on $A$. Hence we can assume by Lemma \ref{lem:normal} that $L=\ell\oplus\cJ|_{V^\perp}$ on $H=V\oplus V^\perp$, where $V$ is of finite dimension and $\cJ$-invariant. Let $E=E^-(\ell|_A)\subset A\times V$ and let $P_\lambda$ be the orthogonal projection onto $E_\lambda$. As in the proof of Theorem \ref{thm:class}, $(1-t)\ell_\lambda+t(I-2P_\lambda)$ is a homotopy of invertible operators on $V$ from $\ell|_A$ to the family of reflections $I-2P$, and it extends to a homotopy of families of selfadjoint operators on $V$ that are parametrised by $X$ and start at $\ell$. Therefore we can assume in addition that $\ell_\lambda=I-2P_\lambda$ for $\lambda\in A$, i.e.\ $\ell_\lambda$ is $-1$ on $E_\lambda$ and $1$ on $E_\lambda^\perp$. Note that $\sfl(L;X,A)=\delta([E])$ by Corollary \ref{cor:reduce}.\\
\emph{Step 2: Reduction to the class of $\ell|_A$.} As $\cJ L=\cJ|_V\,\ell\oplus I$, we obtain from the invariance of the index bundle under multiplication by $\cJ$ and \eqref{eq:indalpha}

\[
\ind(L)=\ind(\cJ L)=\pm\delta[\cJ|_V\,\ell|_A]=\pm\bigl(\delta[\cJ|_V]+\delta[\ell|_A]\bigr).
\]
The map $\cJ|_V$ is constant and so $[\cJ|_V]\in i^*\KO^{-1}(X)=\ker\delta$. Hence $\ind(L)=\pm\delta[\ell|_A]$.\\
\emph{Step 3: Computation of $[\ell|_A]$.} We consider the bundle $E_{\ell|_A}$ over $A\times S^1$ that is obtained by clutching the product bundle $A\times V$, which we also denote by $\Theta(V)$, by means of $\ell|_A$. As $\ell_\lambda$ leaves $E_\lambda$ and $E_\lambda^\perp$ invariant, it is the direct sum of the bundles that are obtained by clutching $E$ by means of $-1$ and $E^\perp$ by means of $1$. The M\"obius bundle $\mathcal M$ is obtained from the product bundle with fibre $\R$ by clutching by means of $-1$. Hence the first bundle is the exterior tensor product $E\otimes\mathcal M$, whereas the second one is the pullback of $E^\perp$ to $A\times S^1$. By using that $[E]+[E^\perp]=[\Theta(V)]$, we obtain

\[
[\ell|_A]=[E_{\ell|_A}]-[\Theta(V)]=[E]\cdot[\mathcal M]+[E^\perp]-[\Theta(V)]=[E]\cdot([\mathcal M]-1)=\eta\cdot[E]\in\KO^{-1}(A).
\]
\emph{Step 4: Conclusion.} The homomorphism $\delta$ commutes with the multiplication by $\eta$ up to sign, see Appendix \ref{app:clutch}. As $2\eta=0$, the signs do not matter, and it follows from the previous steps that

\[
\ind(L)=\delta(\eta\cdot[E])=\eta\cdot\delta([E])=\eta\cdot\sfl(L;X,A).\qedhere
\]
\end{proof}

For $X=[a,b]$, multiplication by $\eta$ is the reduction $\Z\to\Z_2$, and we recover that the parity of a path of selfadjoint operators is $(-1)^{\sfl(L)}$. Theorem \ref{thm:ind} also shows that $2\ind(L)=0$ for selfadjoint families. This was observed in \cite{SkiWaInd}, where it was also shown that for every compact space $Y$ there are selfadjoint families on $Y\times S^1$ with a non-trivial index bundle. For the pair $(D^n,S^{n-1})$ we obtain Table \ref{tab}.

\begin{table}[ht]
\centering
\begin{tabular}{cccl}
\toprule
$n$ mod $8$ & $\sfl(L)$ & $\ind(L)=\eta\sfl(L)$ & \\
\midrule
$1$ & $\Z$ & $\Z_2$ & reduction mod $2$\\
$2$ & $\Z_2$ & $\Z_2$ & isomorphism\\
$3$ & $\Z_2$ & $0$ & \\
$5$ & $\Z$ & $0$ & \\
\bottomrule
\end{tabular}
\medskip
\caption{Values of the spectral flow and of the index bundle for $(D^n,S^{n-1})$. Both invariants vanish in all other cases.}\label{tab}
\end{table}


\section{Computing the spectral flow}\label{sec:comp}

For paths there are two standard methods to compute or estimate the spectral flow. The first one is to add up the signatures of the crossing forms at regular crossings, see Robbin and Salamon \cite{RobbinSalamon} and \cite{FPR}. The second one is to compare a family with another one for which the spectral flow is known, see \cite{PejWa}. In this section we extend both methods to several parameters.


\subsection{Regular crossings}\label{sec:cross}
The following result generalises \cite[Theorem 4.1]{FPR}. Let $L:D\to\FS(H)$ be a $C^1$-family on an open set $D\subset\R^n$ and $\lambda^*\in D$ such that $L_{\lambda^*}$ is not invertible. Following Robbin and Salamon \cite{RobbinSalamon}, who considered paths, we define the \emph{crossing form} of $L$ at $\lambda^*$ as the linear map that assigns to $\xi\in\R^n$ the quadratic form

\[
\Gamma(L,\lambda^*)[\xi]:\ker L_{\lambda^*}\to\R,\qquad u\mapsto\scal{(D_\xi L)_{\lambda^*}u}{u},
\]
where $(D_\xi L)_{\lambda^*}=\frac{d}{dt}\big|_{t=0}L_{\lambda^*+t\xi}$ denotes the derivative of $L$ at $\lambda^*$ in the direction $\xi$. We call $\lambda^*$ a \emph{regular crossing} if $\Gamma(L,\lambda^*)[\xi]$ is non-degenerate for all $\xi\neq0$.

\begin{theorem}\label{thm:cross}
Let $\lambda^*$ be a regular crossing. Then $\lambda^*$ is isolated in $\Sigma(L)$, and for every sufficiently small closed ball $B$ about $\lambda^*$,

\[
\sfl(L;B,\partial B)=\delta\bigl([E^-(\Gamma(L,\lambda^*)|_{S^{n-1}})]\bigr)\in\KO^1(B,\partial B),
\]
where $E^-(\Gamma(L,\lambda^*)|_{S^{n-1}})$ is the bundle over $S^{n-1}\cong\partial B$ of negative eigenspaces of $\Gamma(L,\lambda^*)[\xi]$, $\xi\in S^{n-1}$.
\end{theorem}
For $n=1$ the ranks of this bundle at $-1$ and $1$ are the numbers of positive and negative eigenvalues of $\Gamma(L,\lambda^*)[1]$. By Remark \ref{rem:path}, their difference is the spectral flow, and this is the signature of the crossing form as in \cite{RobbinSalamon} and \cite{FPR}.

\begin{proof}
We follow the proof of \cite[Theorem 4.1]{FPR} for paths, and we can assume that $\lambda^*=0$. The idea is to split off the part of $L_\lambda$ that belongs to the eigenvalues close to $0$, and to compare this family of matrices with its linearisation at $0$.\\
\emph{Step 1: Reduction to $\ker L_0$.} As $L_0$ is a selfadjoint Fredholm operator, $\ker L_0$ is of finite dimension and there is $\varepsilon>0$ such that $\sigma(L_0)\cap[-\varepsilon,\varepsilon]=\{0\}$. Let $B_0\subset D$ be a closed ball about $0$ such that $\pm\varepsilon\notin\sigma(L_\lambda)$ for all $\lambda\in B_0$, and let $Q_\lambda$ be the spectral projection of $L_\lambda$ for the interval $(-\varepsilon,\varepsilon)$. Then $\im Q_0=\ker L_0$, and $Q_\lambda$ depends $C^1$ on $\lambda$, as it can be written as an integral of the resolvent of $L_\lambda$ over the circle of radius $\varepsilon$ about $0$. If $B_0$ is sufficiently small, then the operators

\[
W_\lambda=Q_\lambda Q_0+(I-Q_\lambda)(I-Q_0),\qquad\lambda\in B_0,
\]
are invertible, since $W_0=I$. As $W_\lambda Q_0=Q_\lambda W_\lambda$, the operators $W_\lambda^*W_\lambda$ commute with $Q_0$. Hence the orthogonal operators $U_\lambda=W_\lambda(W_\lambda^*W_\lambda)^{-1/2}$ are a $C^1$-family such that $U_0=I$ and $U_\lambda^*Q_\lambda U_\lambda=Q_0$.\\
As $L_\lambda$ commutes with $Q_\lambda$, the operator $U_\lambda^*L_\lambda U_\lambda$ commutes with $Q_0$. With respect to $H=\ker L_0\oplus(\ker L_0)^\perp$ we thus have

\begin{equation}\label{eq:crosssplit}
U_\lambda^*L_\lambda U_\lambda=\ell_\lambda\oplus L'_\lambda,\qquad\lambda\in B_0,
\end{equation}
where $\ell$ is a $C^1$-family of symmetric operators on the finite-dimensional space $\ker L_0$. The operator $L'_\lambda$ is orthogonally equivalent to the restriction of $L_\lambda$ to $\ker Q_\lambda$, which has no spectrum in $(-\varepsilon,\varepsilon)$. Hence $L'_\lambda$ is invertible for all $\lambda\in B_0$, and it follows that $L_\lambda$ is invertible if and only if $\ell_\lambda$ is invertible. Let now $B\subset B_0$ be a closed ball about $0$ such that $\ell_\lambda$ is invertible for all $\lambda\in\partial B$. Then $\sfl(L;B,\partial B)$ is defined, and by Proposition \ref{prop:prop} (v), \eqref{eq:crosssplit} and Corollary \ref{cor:reduce},

\begin{equation}\label{eq:crossred}
\sfl(L;B,\partial B)=\sfl(U^*LU;B,\partial B)=\delta\bigl([E^-(\ell|_{\partial B})]\bigr).
\end{equation}

\emph{Step 2: The derivative of $\ell$ at $0$.} For $u\in\ker L_0$ we have $\scal{\ell_\lambda u}{u}=\scal{L_\lambda U_\lambda u}{U_\lambda u}$. We differentiate at $\lambda=0$ in the direction $\xi\in\R^n$ and obtain by the product rule, as $U_0=I$ and $L_0$ is selfadjoint,

\[
\scal{(D_\xi\ell)_0u}{u}=\scal{(D_\xi L)_0u}{u}+2\scal{L_0u}{(D_\xi U)_0u}=\scal{(D_\xi L)_0u}{u}=\Gamma(L,0)[\xi](u),
\]
where we have used that $L_0u=0$. Consequently, $(D_\xi\ell)_0$ is the symmetric operator $G_\xi$ on $\ker L_0$ which represents the quadratic form $\Gamma(L,0)[\xi]$, i.e.\ $\scal{G_\xi u}{u}=\Gamma(L,0)[\xi](u)$. As $\ell_0=0$, the differentiability of $\ell$ at $0$ means that

\begin{equation}\label{eq:crosstaylor}
\ell_\lambda=G_\lambda+R_\lambda,\qquad\lim_{\lambda\to0}\frac{\|R_\lambda\|}{|\lambda|}=0.
\end{equation}

\emph{Step 3: Comparison with the crossing form.} By assumption, $G_\xi$ is invertible for all $\xi\in S^{n-1}$. As $S^{n-1}$ is compact and $G_\xi$ is linear in $\xi$, there is $c>0$ such that $\|G_\lambda u\|\geq c|\lambda|\|u\|$ for all $\lambda\in\R^n$ and $u\in\ker L_0$. By \eqref{eq:crosstaylor} there is $r_0>0$ such that $\|R_\lambda\|\leq\frac c2|\lambda|$ if $|\lambda|\leq r_0$, where we can assume that these $\lambda$ belong to $B_0$. For $0<|\lambda|\leq r_0$ and $t\in[0,1]$ we obtain

\[
\|(G_\lambda+tR_\lambda)u\|\geq\frac c2|\lambda|\|u\|,\qquad u\in\ker L_0,
\]
and so the operators $G_\lambda+tR_\lambda$ are invertible. For $t=1$ this shows that $\ell_\lambda$, and thus $L_\lambda$, is invertible if $0<|\lambda|\leq r_0$. Hence $0$ is isolated in $\Sigma(L)$, and \eqref{eq:crossred} holds for every closed ball $B$ about $0$ of radius $r\leq r_0$. Moreover, $G_\lambda+tR_\lambda$, $t\in[0,1]$, is a homotopy of families of invertible symmetric operators over $\partial B$ from $G|_{\partial B}$ to $\ell|_{\partial B}$. Therefore the bundles $E^-(\ell|_{\partial B})$ and $E^-(G|_{\partial B})$ are isomorphic, and

\[
\sfl(L;B,\partial B)=\delta\bigl([E^-(G|_{\partial B})]\bigr).
\]
Finally, $G_{r\xi}=rG_\xi$ and so $E^-(G_{r\xi})=E^-(G_\xi)$ for $\xi\in S^{n-1}$. Under the identification $S^{n-1}\cong\partial B$, $\xi\mapsto r\xi$, the bundle $E^-(G|_{\partial B})$ is thus $E^-(\Gamma(L,0)|_{S^{n-1}})$.
\end{proof}

\begin{remark}\label{rem:cliff}
As $\Gamma(L,\lambda^*)$ is linear in $\xi$, the forms at $\xi$ and $-\xi$ have opposite signature. If $n\geq2$, then $S^{n-1}$ is connected and so the signature does not depend on $\xi\in S^{n-1}$ at a regular crossing. Hence it vanishes, and the dimension of $\ker L_{\lambda^*}$ is even. If $\Gamma[\xi]^2=|\xi|^2I$, then $\Gamma$ is a representation of a Clifford algebra by symmetric matrices, and by Atiyah, Bott and Shapiro \cite{ABS} a generator of $\KO^1(D^n,S^{n-1})$ can be realised in this way for every $n$. For $n=2$ and $n=3$ we can take

\[
\Gamma[\xi]=\begin{pmatrix}\xi_1&\xi_2\\\xi_2&-\xi_1\end{pmatrix}\text{ on }\R^2,\qquad\Gamma[\xi]=\xi_1\sigma_1+\xi_2\sigma_2+\xi_3\sigma_3\text{ on }\C^2=\R^4,
\]
where $\sigma_1,\sigma_2,\sigma_3$ are the Pauli matrices. The bundles of negative eigenspaces are the M\"obius bundle over $S^1$ and a plane bundle over $S^2$ of Euler number $\pm1$, respectively.
\end{remark}

\begin{corollary}\label{cor:cross}
Let $D\subset\R^n$, $n\geq2$, be open and let $f:D\times H\to\R$ be a continuous family of $C^2$-functionals such that $\nabla f_\lambda(0)=0$ for all $\lambda\in D$ and the Hessians $L_\lambda$ at $0$ are a $C^1$-family in $\FS(H)$. If $\lambda^*$ is a regular crossing of $L$ and $E^-(\Gamma(L,\lambda^*)|_{S^{n-1}})$ is not trivial in $\rJO(S^{n-1})$, then $\lambda^*$ is a bifurcation point.
\end{corollary}
\begin{proof}
Let $B$ be a small closed ball about $\lambda^*$. By Theorem \ref{thm:cross}, $J(\sfl(L;B,\partial B))\neq0$, and so there is a bifurcation point in $B$ by Theorem \ref{thm:bif}. As $L_\lambda$ is invertible for $\lambda\in B\setminus\{\lambda^*\}$, this point is $\lambda^*$.
\end{proof}


\subsection{The comparison principle}\label{sec:compare}
For selfadjoint operators we write $S\leq T$ if $T-S$ is positive semi-definite. The comparison principle in \cite[Theorem 7.1]{PejWa} says that $\sfl(h_0)\leq\sfl(h_1)$ if $h$ is a homotopy of paths in $\FS(H)$ which is non-increasing at the left endpoint and non-decreasing at the right endpoint of the interval. For unbounded operators see also \cite{StaWa}, and for further applications to Hamiltonian systems with one parameter \cite{CyJaWa}. In several parameters the values of the spectral flow are not ordered in a useful way. The group $\rKO(S^{n-1})$ can be $\Z_2$, and also if it is $\Z$, each of its elements is the class of a vector bundle up to product bundles. The following theorem shows, however, that the difference of the spectral flows is given by vector bundles that we know explicitly, and in particular we have control of their ranks.

\begin{theorem}\label{thm:comp}
Let $X$ be a compact contractible Hausdorff space and let $A\subset X$ be closed and non-empty. Let $h:[0,1]\times X\to\FS(H)$ be continuous and let $M=h_0$ and $L=h_1$ be invertible on $A$. Let $A=A_-\cup A_+$ be the union of two disjoint closed sets, one of which may be empty, such that for all $s\in[0,1]$

\begin{equation}\label{eq:mono}
h_{s,\lambda}\leq M_\lambda\quad(\lambda\in A_-),\qquad h_{s,\lambda}\leq L_\lambda\quad(\lambda\in A_+).
\end{equation}
Then $Q_-=E^-(L|_{A_-})\cap E^+(M|_{A_-})$ and $Q_+=E^+(L|_{A_+})\cap E^-(M|_{A_+})$ are vector bundles of finite rank, and

\[
\sfl(L;X,A)-\sfl(M;X,A)=\delta([Q_-]-[Q_+])\in\KO^1(X,A),
\]
where $Q_\pm$ is extended by the bundle of rank $0$ to $A$.
\end{theorem}

Note that \eqref{eq:mono} implies $L_\lambda\leq M_\lambda$ for $\lambda\in A_-$ and $M_\lambda\leq L_\lambda$ for $\lambda\in A_+$, as $h_1=L$ and $h_0=M$. The assumption \eqref{eq:mono} holds in particular if $s\mapsto h_{s,\lambda}$ is non-increasing for $\lambda\in A_-$ and non-decreasing for $\lambda\in A_+$. For $X=[a,b]$, $A_-=\{a\}$ and $A_+=\{b\}$ we obtain under the identification $\KO^1(X,A)\cong\KO(A)/i^*\KO(X)\cong\Z$, $(k,l)\mapsto k-l$, that

\[
\sfl(L;X,A)-\sfl(M;X,A)=\dim(E^-(L_a)\cap E^+(M_a))+\dim(E^+(L_b)\cap E^-(M_b))\geq0,
\]
which is the comparison principle of \cite{PejWa}.

\begin{proof}
By replacing $h$ by $\widehat h$ as in \eqref{eq:hat} we can assume that $h$ has values in $\FS^i(H)$, as this does not change the spaces $Q_\pm$ and the inequalities \eqref{eq:mono}.\\
\emph{Step 1: Normal form over one point.} Let $\lambda\in A_-$ and $N=E^-(M_\lambda)$. As $h_{s,\lambda}\leq M_\lambda$, the operators $h_{s,\lambda}$ are negative definite on $N$. With respect to $H=N\oplus N^\perp$ we can thus write

\begin{equation}\label{eq:schur}
h_{s,\lambda}=\begin{pmatrix}-a_s&b_s^*\\b_s&d_s\end{pmatrix}=U_s^*\begin{pmatrix}-a_s&0\\0&G_s\end{pmatrix}U_s,\qquad U_s=\begin{pmatrix}I&-a_s^{-1}b_s^*\\0&I\end{pmatrix},\qquad G_s=d_s+b_sa_s^{-1}b_s^*,
\end{equation}
where $a_s$ is positive definite. The operators $G_s$ are a path in $\FS(N^\perp)$. Since $G_0=M_\lambda|_{N^\perp}$ is positive definite, all $G_s$ are essentially positive. Moreover, $G_1$ is invertible as $L_\lambda$ is.\\
We claim that $E^-(G_1)$ is isomorphic to $E^-(L_\lambda)\cap E^+(M_\lambda)$. Let $R=E^+(L_\lambda)$ and $W=U_1^{-1}(N\oplus E^-(G_1))$, which contains $N$. By \eqref{eq:schur}, $L_\lambda$ is negative definite on $W$ and positive definite on its orthogonal complement $U_1^{-1}(E^+(G_1))$ with respect to the form $\scal{L_\lambda\cdot}{\cdot}$. For $w\in W$ and $r\in R$ we have $\scal{L_\lambda(r+w)}{r-w}=\scal{L_\lambda r}{r}-\scal{L_\lambda w}{w}\geq c(\|r\|^2+\|w\|^2)$ for some $c>0$. By the Cauchy--Schwarz inequality, there is $c'>0$ such that $\|r+w\|\geq c'(\|r\|^2+\|w\|^2)^{1/2}$ for all $w\in W$ and $r\in R$. Hence $W\cap R=0$, and as $W$, $R$ and $N\subset W$ are closed, $W\oplus R$ and $N\oplus R$ are closed as well. If $W\oplus R\neq H$, then there is $v\neq0$ such that $\scal{L_\lambda v}{u}=0$ for all $u\in W\oplus R$. By the orthogonality to $R$ we have $v\in E^-(L_\lambda)$, and by the orthogonality to $W$ we have $\scal{L_\lambda v}{v}>0$, which is a contradiction. Hence $H=W\oplus R$. Note that $U_1$ maps $N$ onto $N$ and $W$ onto $N\oplus E^-(G_1)$. As $N\subset W$ and $H=W\oplus R$, the inclusion $W\subset H$ induces an isomorphism $W/N\cong H/(N\oplus R)$. Since $N\oplus R$ is closed and $M_\lambda$, $L_\lambda$ are invertible, we obtain

\[
E^-(G_1)\cong W/N\cong H/(N\oplus R)\cong N^\perp\cap R^\perp=E^+(M_\lambda)\cap E^-(L_\lambda).
\]
\emph{Step 2: Normal form over $A$.} In Step 1 the point $\lambda\in A_-$ was fixed and we have suppressed it in the notation of $N$, $U_s$, $a_s$, $b_s$, $d_s$ and $G_s$. We now let $\lambda$ vary, so that these are families parametrised by $A_-$, and we first show that they depend continuously on $\lambda$. As $M_\lambda$ and $L_\lambda$ are invertible, the orthogonal projections $P^N_\lambda$ and $P^R_\lambda$ onto $N_\lambda=E^-(M_\lambda)$ and $R_\lambda=E^+(L_\lambda)$ depend continuously on $\lambda\in A_-$. Hence the same is true for the decomposition $H=N_\lambda\oplus N_\lambda^\perp$ and for all operators in \eqref{eq:schur}. Since the operators $G_{1,\lambda}$ are invertible, the spaces $E^-(G_{1,\lambda})$ are the fibres of a vector bundle over $A_-$, which is of finite rank and which we denote by $E^-(G_1)$. We now consider the operators $T_\lambda=P^N_\lambda+P^R_\lambda$. By Step 1, the map $N_\lambda\times R_\lambda\to H$, $(u,r)\mapsto u+r$, is injective and has a closed image. Its adjoint is $v\mapsto(P^N_\lambda v,P^R_\lambda v)$, and so its composition with the adjoint is $T_\lambda$. Consequently, $T_\lambda$ is positive definite on $N_\lambda\oplus R_\lambda$, and its kernel is

\[
(N_\lambda\oplus R_\lambda)^\perp=E^-(L_\lambda)\cap E^+(M_\lambda)=(Q_-)_\lambda.
\]
By Step 1, the dimension of $\ker T_\lambda$ is the rank of $E^-(G_1)$ at $\lambda$, which is locally constant. Hence the orthogonal projection $P^Q_\lambda$ onto $\ker T_\lambda$ depends continuously on $\lambda$, and $Q_-$ is a vector bundle over $A_-$. Finally, the isomorphism from Step 1 is given by

\[
E^-(G_1)_\lambda\to(Q_-)_\lambda,\qquad w\mapsto P^Q_\lambda U_1^{-1}w,
\]
and so $E^-(G_1)$ and $Q_-$ are isomorphic vector bundles.\\
Let $\Pi=\Pi_\lambda$ be the orthogonal projection onto $E^-(G_{1,\lambda})\subset N_\lambda^\perp$. If we replace $a_s$, $a_s^{-1}b_s^*$ and $G_s$ in \eqref{eq:schur} by

\[
(1-t)a_s+tI,\qquad(1-t)a_s^{-1}b_s^*,\qquad(1-t)G_s+t(I-2s\Pi),\qquad t\in[0,1],
\]
then we obtain a homotopy in $\FS^i(H)$ from $h|_{[0,1]\times A_-}$ to the family $h'_{s,\lambda}=-I_N\oplus(I-2s\Pi)$, since the essentially positive operators on $N^\perp$ are convex. For $s=0$ and $s=1$ the operators are invertible for all $t$, as $G_0$ and $I$ are positive definite, and as $G_1$ commutes with $I-2\Pi$ and has the same negative spectral subspace.\\
For $\lambda\in A_+$ we apply the same construction to the path $s\mapsto h_{1-s,\lambda}$, and we obtain a homotopy to $h'_{s,\lambda}=-I_N\oplus(I-2(1-s)\Pi)$, where now $N=E^-(L_\lambda)$ and $\im\Pi\cong Q_+$. As $\FS^i(H)$ is an open subset of a Banach space, the homotopy on $[0,1]\times A$ can be extended to a homotopy on $[0,1]\times X$ starting at $h$, by the homotopy extension property. Indeed, by Tietze's theorem for maps with values in a Banach space, this homotopy and $h$ extend to a continuous family $F_{t,s,\lambda}$ of selfadjoint operators for $(t,s,\lambda)\in[0,1]\times[0,1]\times X$ such that $F_0=h$. As $[0,1]$ is compact, there is an open neighbourhood $O$ of $[0,1]\times A$ in $[0,1]\times X$ such that $F_{t,s,\lambda}\in\FS^i(H)$ for all $t\in[0,1]$ and $(s,\lambda)\in O$. Now we can take $F_{t\chi(s,\lambda),s,\lambda}$, where $\chi:[0,1]\times X\to[0,1]$ is continuous, $1$ on $[0,1]\times A$ and $0$ outside $O$. The extension does not change the spectral flows of $h_0$ and $h_1$ by Proposition \ref{prop:prop} (iii). Therefore we can assume that $h=h'$ on $[0,1]\times A$. In particular, $h_{s,\lambda}-h_{s',\lambda}$ has finite rank for all $\lambda\in A$ and $s,s'\in[0,1]$.\\
\emph{Step 3: Comparison of the endpoints.} Let $Q$ be the bundle over $A$ with fibres $\im\Pi$. As $[0,1]\times X$ is contractible, $h$ has a parametrix $\mathcal N:[0,1]\times X\to\GL(H)$ with respect to a symmetry $\cJ$. By definition, and by the identification \eqref{eq:delta},

\[
\sfl(M;X,A)=\mred\bigl((\mathcal N_0^*h_0\mathcal N_0)|_A\bigr),\qquad\sfl(L;X,A)=\mred\bigl((\mathcal N_1^*h_1\mathcal N_1)|_A\bigr).
\]
For $\lambda\in A$, the operators $\mathcal N_s^*h_1\mathcal N_s$ are invertible, and they differ from $\mathcal N_s^*h_s\mathcal N_s$, and thus from $\cJ$, by compact operators. Consequently, $\sfl(L;X,A)=\mred((\mathcal N_0^*h_1\mathcal N_0)|_A)$ by Lemma \ref{lem:mred} (i).\\
Let $\Theta^r$ be a product bundle over $A$ that contains a copy of $Q$ as a subbundle, and let $\rho$ be the reflection on $\Theta^r$ that is $-1$ on $Q$ and $1$ on $Q^\perp$. We set $\ell_0=\rho$, $\ell_1=I$ over $A_-$ and $\ell_0=I$, $\ell_1=\rho$ over $A_+$. The families $h_0\oplus \ell_0$ and $h_1\oplus \ell_1$ of operators on $H\oplus\R^r$ coincide on the orthogonal complement of $Q\oplus Q$. On $Q\oplus Q$ they are

\[
\pm\begin{pmatrix}I&0\\0&-I\end{pmatrix}\quad\text{and}\quad\pm\begin{pmatrix}-I&0\\0&I\end{pmatrix},
\]
respectively, where the sign is $+$ over $A_-$ and $-$ over $A_+$. By a rotation in $Q\oplus Q$ they are homotopic through invertible operators which only differ by operators of finite rank. The homotopy is given by $\pm R_t\operatorname{diag}(I,-I)R_t^*$, $t\in[0,\frac\pi2]$, where $R_t$ is the rotation by the angle $t$ in $Q\oplus Q$. If we transform this homotopy by $\mathcal N_0\oplus I$, then we obtain a homotopy of invertible compact perturbations of $\cJ\oplus I$. If $P$ is admissible for a family $T=\cJ+K$ as in Section \ref{sec:red} and $\im P$ is sufficiently large, then $P\oplus I$ is admissible for $T\oplus\ell$ with respect to $\cJ\oplus I$. Hence $\mred(T\oplus \ell)=\mred(T)+[E^-(\ell)]$ for families $\ell$ of invertible symmetric matrices, and so

\[
\sfl(M;X,A)+[Q_-]=\mred\bigl((\mathcal N_0^*h_0\mathcal N_0)|_A\oplus \ell_0\bigr)=\mred\bigl((\mathcal N_0^*h_1\mathcal N_0)|_A\oplus \ell_1\bigr)=\sfl(L;X,A)+[Q_+].\qedhere
\]
\end{proof}

If $L_\lambda-M_\lambda$ is compact for all $\lambda\in X$, then $h_{s}=(1-s)M+sL$ is a homotopy in $\FS(H)$ which is monotone over $A$ if $L$ and $M$ are comparable there. This yields the following version of \cite[Corollary 7.2]{PejWa}, which contains Theorem \ref{thm:compact}.

\begin{corollary}\label{cor:compact}
Let $L,M:X\to\FS(H)$ be invertible on $A$ and such that $L_\lambda-M_\lambda$ is compact for all $\lambda\in X$. If $L_\lambda\leq M_\lambda$ for all $\lambda\in A$, then

\[
\sfl(L;X,A)-\sfl(M;X,A)=\delta([E^-(L|_A)\cap E^+(M|_A)])\in\KO^1(X,A).
\]
\end{corollary}


\subsection{Bundles of small rank}
For $n\geq2$ such that $\rKO(S^{n-1})\neq0$, let $k_n$ be the minimal rank of a vector bundle over $S^{n-1}$ that is not stably trivial, and let $k_n=\infty$ if $\rKO(S^{n-1})=0$. Then

\begin{equation}\label{eq:kn}
k_2=1,\qquad k_3=2,\qquad k_5=3,\qquad k_{4l+1}\geq2l+1\quad(l\geq1).
\end{equation}
Indeed, a bundle over $S^2$ that is not stably trivial has non-trivial second Stiefel--Whitney class. A bundle over $S^{4l}$ that is not stably trivial has non-trivial Pontryagin class $p_l$. But $p_l=0$ if the rank is less than $2l$, and $p_l=e^2=0$ if the rank is $2l$, as the Euler class $e$ belongs to $H^{2l}(S^{4l};\Z)=0$. Finally, there are bundles of rank $3$ over $S^4$ with $p_1\neq0$, for instance the bundle of self-dual two-forms.

\begin{corollary}\label{cor:sandwich}
Let $(X,A)=(D^n,S^{n-1})$, $n\geq2$. Let $M_1,M_2:X\to\FS(H)$ be invertible on $A$ and let $L:X\to\FS(H)$ be such that $L-M_1$ and $L-M_2$ are compact on $X$ and $M_1\leq L\leq M_2$ on $A$. Let $k$ be the rank of $E^-(M_1|_A)\cap E^+(M_2|_A)$.

\begin{enumerate}[label=(\roman*)]
\item If $k=0$, then $L$ is invertible on $A$ and $\sfl(L;X,A)=\sfl(M_1;X,A)=\sfl(M_2;X,A)$.
\item If $k<k_n$ and $L$ is invertible on $A$, then $\sfl(L;X,A)=\sfl(M_1;X,A)=\sfl(M_2;X,A)$.
\end{enumerate}
\end{corollary}

\begin{proof}
Let $\lambda\in A$, $N=E^-(M_{2,\lambda})$ and $R=E^+(M_{1,\lambda})$. Then $L_\lambda$ is negative definite on $N$ and positive definite on $R$, and by the proof of Theorem \ref{thm:comp} the space $N\oplus R$ is closed and of codimension $k$. If $k=0$, then the inequality $\scal{L_\lambda(r+w)}{r-w}\geq c(\|r\|^2+\|w\|^2)$ for $r\in R$, $w\in N$ and some $c>0$ shows that $\|L_\lambda u\|\geq c'\|u\|$, $u\in H$, for some $c'>0$. As $L_\lambda$ is selfadjoint, it is invertible.\\
It remains to show the equality of the spectral flows in (i) and (ii), where we can now assume in both cases that $L$ is invertible on $A$ and $k<k_n$. By Corollary \ref{cor:compact}, $\sfl(M_1;X,A)-\sfl(M_2;X,A)$ is the class of a bundle of rank $k$, and $\sfl(L;X,A)-\sfl(M_2;X,A)$ is the class of a bundle of rank $k'=\dim(W/N)$, where $W\supset N$ is the space in the proof of Theorem \ref{thm:comp} for $M_2$ and $L$. As $L_\lambda$ is negative definite on $W$, and $L_\lambda\geq M_{1,\lambda}$ is positive definite on $R$, we have $W\cap R=0$. Hence $W/N$ injects into $H/(N\oplus R)$ and $k'\leq k<k_n$. Therefore both classes vanish in $\rKO(S^{n-1})$.
\end{proof}

For $k=0$ this can also be seen from the homotopy invariance of the spectral flow. For $k>0$ eigenvalues may cross $0$ between $M_1$ and $M_2$ at parameters in $A$, but they are not sufficiently many to change the spectral flow.


\subsection{Isolated singular points}
For paths, the spectral flow at an isolated singular point $\lambda^*$ is bounded by $\dim\ker L_{\lambda^*}$, and this was used in \cite{PejWa} for estimates of the number of bifurcation points. For several parameters there is the following substitute.

\begin{proposition}\label{prop:isolated}
Let $n\geq2$, let $L:D^n\to\FS(H)$ be continuous and let $\lambda^*\in D^n\setminus S^{n-1}$ be an isolated point of $\Sigma(L)$. Let $B$ be a small closed ball about $\lambda^*$. If $\sfl(L;B,\partial B)\neq0$, then $\dim\ker L_{\lambda^*}\geq2k_n$.
\end{proposition}

\begin{proof}
Let $\varepsilon>0$ be such that $0$ is the only point of $\sigma(L_{\lambda^*})$ in $[-\varepsilon,\varepsilon]$. If $B$ is small, then the spectral projections $Q_\lambda$ of $L_\lambda$ for $(-\varepsilon,\varepsilon)$ are continuous in $\lambda\in B$, and as in the proof of Theorem \ref{thm:cross} there is a continuous family $U$ of orthogonal operators such that $U_\lambda^*Q_\lambda U_\lambda=Q_{\lambda^*}$. Let $\ell_\lambda$ be the restriction of $U_\lambda^*L_\lambda U_\lambda$ to $\im Q_{\lambda^*}=\ker L_{\lambda^*}$. By Proposition \ref{prop:prop} (v) and Corollary \ref{cor:reduce}, $\sfl(L;B,\partial B)$ is the class of the bundle $E^-(\ell|_{\partial B})$. The sum of $E^-(\ell|_{\partial B})$ and $E^+(\ell|_{\partial B})$ is the product bundle with fibre $\ker L_{\lambda^*}$. Hence, if one of them is not stably trivial, then neither is the other one, and both have rank at least $k_n$.
\end{proof}

For $n=2$ and $n=3$ the estimates $\dim\ker L_{\lambda^*}\geq2$ and $\dim\ker L_{\lambda^*}\geq4$ are sharp by the two examples in Remark \ref{rem:cliff}.\\
If a path has only finitely many singular points, then it has at least $|\sfl(L)|/m$ bifurcation points, where $m$ is the maximal dimension of the kernels, see \cite[Theorem 2.1]{PejWa}. This follows from the bound for the spectral flow at isolated singular points that we mentioned above. The following example shows that there is no such bound, and thus no such estimate, for several parameters. Let $n=5$ and let $\gamma\subset S^4\times\mathbb H^2$ be the tautological quaternionic line bundle over $S^4=\mathbb H\mathrm P^1$. The class $[\gamma]-[\Theta^4]$ generates $\rKO(S^4)\cong\Z$, see Appendix \ref{app:rel}. For $j\in\Z$ let $g_j:S^4\to S^4$ be a map of degree $j$. Then $E_j=g_j^*\gamma$ is a subbundle of $S^4\times\mathbb H^2$, and $[E_j]-[\Theta^4]$ is $j$ times this generator. Let $\rho_\xi$, $\xi\in S^4$, be the reflection of $\mathbb H^2=\R^8$ that is $-1$ on $(E_j)_\xi$ and $1$ on its orthogonal complement. Then

\[
L_\lambda=|\lambda|\,\rho_{\lambda/|\lambda|}\quad(\lambda\neq0),\qquad L_0=0,
\]
is a continuous family on $D^5$ whose only singular point is $\lambda=0$, and $E^-(L|_{S^4})=E_j$. Hence $\dim\ker L_0=8$ for all $j$, whereas $\sfl(L;D^5,S^4)$ is $j$ times a generator of $\KO^1(D^5,S^4)\cong\Z$.


\section{Periodic solutions of Hamiltonian systems}\label{sec:ham}

In this section we give one application for each of the two methods in Section \ref{sec:comp}. We first fix the common setting. Let \[J_0=\begin{pmatrix}0&-I_N\\I_N&0\end{pmatrix}\] be the standard symplectic matrix on $\R^{2N}$, so that $J_0^2=-I$ and $J_0^T=-J_0$. Let $\mathcal H:X\times S^1\times\R^{2N}\to\R$, $S^1=\R/2\pi\Z$, be continuous and $C^2$ in $z$ with derivatives continuous in all variables. We assume that there are constants $C,s>0$ such that $|D^2_z\mathcal H_\lambda(t,z)|\leq C(1+|z|^s)$, that $\nabla_z\mathcal H_\lambda(t,0)=0$, and consider the $2\pi$-periodic solutions of

\begin{equation}\label{eq:ham}
\dot z(t)=J_0\nabla_z\mathcal H_\lambda(t,z(t)).
\end{equation}
This equation is equivalent to $J_0\dot z(t)+\nabla_z\mathcal H_\lambda(t,z(t))=0$, and its $2\pi$-periodic solutions are the critical points of

\[
f_\lambda(z)=\tfrac12\int_0^{2\pi}\scal{J_0\dot z}{z}\,dt+\int_0^{2\pi}\mathcal H_\lambda(t,z)\,dt,
\]
which extends to a $C^2$-functional on the Sobolev space $H^{1/2}(S^1,\R^{2N})$, see \cite{FPRII}. By a bifurcation point for \eqref{eq:ham} we mean a bifurcation point of this family of functionals. The bifurcating solutions also converge to $0$ uniformly. Indeed, if $z_j$ are solutions of \eqref{eq:ham} that converge to $0$ in $H^{1/2}(S^1,\R^{2N})$, then they converge to $0$ in $L^p(S^1,\R^{2N})$ for all $p<\infty$. As $|\nabla_z\mathcal H_\lambda(t,z)|\leq C(1+|z|^s)|z|$, it follows from \eqref{eq:ham} that $\dot z_j\to0$ in $L^2(S^1,\R^{2N})$, and so $z_j\to0$ in $H^1(S^1,\R^{2N})$. For a continuous family $S$ of symmetric matrices $S_\lambda(t)$ we denote by $L_S$ the family of selfadjoint operators on $H^{1/2}(S^1,\R^{2N})$ that is given by the quadratic forms

\begin{equation}\label{eq:LS}
z\mapsto\int_0^{2\pi}\scal{J_0\dot z}{z}\,dt+\int_0^{2\pi}\scal{S_\lambda(t)z}{z}\,dt .
\end{equation}
The operators $L_{S,\lambda}$ are strongly indefinite and Fredholm, and their kernels consist of the $2\pi$-periodic solutions of $\dot z=J_0S_\lambda(t)z$. The Hessians of $f_\lambda$ at $0$ are $L_S$ for $S_\lambda(t)=D^2_z\mathcal H_\lambda(t,0)$. If we regard $\R^{2N}$ as a complex vector space with the multiplication by $i$ given by $J_0$, then the Fourier expansion of $z$ is

\begin{equation}\label{eq:fourier}
z(t)=\sum_{m\in\Z}e^{mJ_0t}w_m,\qquad w_m\in\R^{2N},\qquad\text{and}\qquad J_0\tfrac{d}{dt}\,e^{mJ_0t}w=-m\,e^{mJ_0t}w .
\end{equation}

\subsection{Crossing forms: coupled oscillators in 1:1 resonance}\label{sec:osc}
We now prove Theorem \ref{thm:osc}. Let $N=2$ and identify $\R^4$ with $\C^2$ such that $J_0$ is multiplication by $i$. Then \eqref{eq:ham} is the system in Theorem \ref{thm:osc}. For $\lambda\in\R^3$ we write $\lambda\cdot\sigma=\lambda_1\sigma_1+\lambda_2\sigma_2+\lambda_3\sigma_3$. The Hessian of the Hamiltonian in Theorem \ref{thm:osc} at $z=0$ is $S_\lambda=I+\lambda\cdot\sigma$. For $\lambda=0$ the linearisation of \eqref{eq:ham} consists of two uncoupled oscillators of the same frequency. The parameter $\lambda_3$ is a detuning of the frequencies, $\lambda_1$ is the strength of a coupling of the positions and momenta, and $\lambda_2$ describes a coupling by the angular momentum. Indeed, for $z=p+iq$ with $p,q\in\R^2$ the corresponding terms in the Hamiltonian are $\frac12(|z_1|^2-|z_2|^2)$, $p_1p_2+q_1q_2$ and $p_1q_2-p_2q_1$. By Han{\ss}mann and Hoveijn \cite[Theorem 1.1]{HanHov}, these are the three linear parameters in the unfolding of the $1{:}1$ resonance, which occurs persistently in families with three parameters. For coupled mechanical oscillators with a detuning and their description by a two-level system, see \cite{FrimmerNovotny}.

\begin{proof}[Proof of Theorem \ref{thm:osc}]
Let $L=L_S$. By \eqref{eq:fourier}, the kernel of $L_0$ consists of the functions $z(t)=e^{J_0t}w$, $w\in\C^2$. As $\lambda\cdot\sigma$ commutes with $J_0$, it follows from \eqref{eq:LS} that the crossing form at $0$ is

\begin{equation}\label{eq:crossosc}
\Gamma(L,0)[\lambda](e^{J_0t}w)=\int_0^{2\pi}\scal{(\lambda\cdot\sigma)e^{J_0t}w}{e^{J_0t}w}\,dt=2\pi\scal{(\lambda\cdot\sigma)w}{w} .
\end{equation}
Since $(\lambda\cdot\sigma)^2=|\lambda|^2I$, this is non-degenerate for $\lambda\neq0$, and so $0$ is a regular crossing. The negative eigenspaces of the crossing form for $\lambda\in S^2$ are a complex line bundle with first Chern number $\pm1$. Its second Stiefel--Whitney class is non-trivial, so that it represents the generator of $\rKO(S^2)\cong\Z_2$, on which $J$ is injective. Hence $0$ is a bifurcation point by Corollary \ref{cor:cross}.\\
Suppose that there are constant solutions $z_j\neq0$ with $z_j\to0$ for $\lambda=\lambda_j\to0$. Then $\nabla_z\mathcal H_{\lambda_j}(t,z_j)=0$, which is impossible for large $j$ as $D^2_z\mathcal H_0(t,0)=I$ is invertible. Hence the solutions close to $0$ are not constant. Finally, let $B$ be a small closed ball about $0$. Then $\ind(L)\in\KO^0(B,\partial B)\cong\rKO(S^3)=0$. Every path in $B$ with endpoints in $B\setminus\{0\}$ is homotopic with fixed endpoints to a path in $B\setminus\{0\}$, where $L$ is invertible. Hence its spectral flow vanishes.
\end{proof}

\begin{remark}
If $\mathcal H_\lambda$ does not depend on $t$, there is an elementary and stronger argument. Then $f_\lambda$ is invariant under time shifts, and after a Lyapunov--Schmidt reduction we have to solve $(\lambda\cdot\sigma)y=\nabla q_\lambda(y)$ for $y\in\C^2$, where $\nabla q_\lambda(y)=o(|y|)$ is orthogonal to $iy$. As $\lambda\mapsto(\lambda\cdot\sigma)y$ is $|y|$ times an isometry of $\R^3$ onto $(iy)^\perp$, Brouwer's theorem yields a solution $\lambda$ for every small $y\neq0$. Theorem \ref{thm:osc} is thus of interest for periodically forced systems, where this symmetry is broken.
\end{remark}

A mechanical system with these three parameters is the Foucault pendulum with a slightly anisotropic suspension. The effect of the anisotropy was first analysed by Kamerlingh Onnes in his dissertation \cite{KamerlinghOnnes}, see \cite{SchulzDuBois} for a modern account in terms of degenerate perturbation theory. For Foucault pendulums with parametric excitation we refer to \cite{Pippard,Cartmell}. Let $q\in\R^2$, $|q|<1$, be the horizontal position of the bob of a spherical pendulum of length $1$ in the frame of a rotating platform, and let $p\in\R^2$ be the conjugate momentum. If the pivot is vibrated vertically with period $2\pi$, then this amounts to a time-dependent gravitational acceleration $1+e(t)$, and for $z=(p,q)$ the Hamiltonian is

\begin{equation}\label{eq:pendulum}
\begin{split}
\mathcal H_\lambda(t,p,q)=\ &\tfrac12\bigl(|p|^2-\scal{q}{p}^2\bigr)+(1+e(t))\bigl(1-\sqrt{1-|q|^2}\bigr)\\
&+\tfrac a2(q_1^2-q_2^2)+b\,q_1q_2-\Omega(q_1p_2-q_2p_1),\qquad\lambda=(a,b,\Omega).
\end{split}
\end{equation}
Here $a$ and $b$ describe the anisotropy of the suspension and $\Omega$ is the angular velocity of the platform.

\begin{corollary}\label{cor:pendulum}
For every sufficiently small closed ball $B\subset\R^3$ about $0$ there is $\rho>0$ such that for every continuous $2\pi$-periodic function $e$ with $|e(t)|\leq\rho$, $t\in S^1$, there is a point in the interior of $B$ at which non-constant $2\pi$-periodic motions of the pendulum \eqref{eq:pendulum} bifurcate from the equilibrium $z=0$.
\end{corollary}

\begin{proof}
We can multiply $\mathcal H_\lambda$ by a cut-off function that is $1$ near $z=0$. As the bifurcating solutions converge to $0$ uniformly, they are solutions of the original equation.\\
Let first $e=0$. The kernel of the Hessian $L_0$ consists of the functions $e^{J_0t}w$, $w\in\R^4$, as above. If we identify $(p,q)$ with $p+iq\in\C^2$, then $J_0$ is multiplication by $i$. The quadratic form of the second line of \eqref{eq:pendulum} is given by a symmetric matrix $G_\lambda$, and its average $\frac1{2\pi}\int_0^{2\pi}e^{-J_0t}G_\lambda e^{J_0t}\,dt$ is the part of $G_\lambda$ that commutes with $J_0$. This is $\frac b2\sigma_1+\Omega\sigma_2+\frac a2\sigma_3$. Consequently, the crossing form at $0$ is \eqref{eq:crossosc} for the parameters $(\frac b2,\Omega,\frac a2)$ instead of $\lambda$. As in the previous proof, $0$ is a regular crossing, and $\sfl(L;B,\partial B)$ is the generator of $\rKO(S^2)$ for every small ball $B$.\\
If $e\neq0$, then the Hessians change by operators of norm at most $c\sup|e|$ for a constant $c$. As $L_\lambda$ is invertible for $\lambda$ in the compact set $\partial B$, the spectral flow over $(B,\partial B)$ is the same for all $e$ such that $\sup|e|$ is small, and the existence of a bifurcation point in $B\setminus\partial B$ follows from Theorem \ref{thm:bif}.\\
Finally, let $B$ and $\rho$ be so small that $\|D^2_z\mathcal H_\lambda(t,z)-I\|\leq\frac12$ for $\lambda\in B$, $t\in S^1$ and all sufficiently small $z$. If $z_0$ is a small constant solution of \eqref{eq:ham}, then $\nabla_z\mathcal H_\lambda(t,z_0)=0$. As $\nabla_z\mathcal H_\lambda(t,0)=0$, the mean value theorem yields $|\nabla_z\mathcal H_\lambda(t,z_0)|\geq\frac12|z_0|$, and so $z_0=0$. Hence the bifurcating solutions are not constant.
\end{proof}

Note that we neglect friction, so that Corollary \ref{cor:pendulum} is a statement about the ideal system.


\subsection{The comparison principle: counting integers}\label{sec:commute}
For one parameter, bifurcation was obtained in \cite{CyJaWa} from a comparison with linear systems $\dot z=J_0C_\lambda z$, where $C_\lambda$ is a path of matrices that commute with $J_0$. In this case the spectral flow counts how often the eigenvalues of $C_\lambda$ pass through integers. We now show that in several parameters the integers are weighted by vector bundles.\\
Let $B_\lambda$, $\lambda\in X$, be a continuous family of symmetric matrices that commute with $J_0$. Then $B_\lambda$ is a Hermitian matrix on $\C^N=(\R^{2N},J_0)$, and we denote its eigenvalues by $\mu_1(B_\lambda)\leq\dots\leq\mu_N(B_\lambda)$. If they are not integers for $\lambda\in A$, then for every $j\in\Z$ the sum of the eigenspaces of $B_\lambda$ for the eigenvalues in $(j,j+1)$ is the fibre of a complex vector bundle $F_j(B)$ over $A$. As $A$ is compact, the eigenvalues of $B_\lambda$, $\lambda\in A$, are bounded, and so $F_j(B)=0$ for all but finitely many $j\in\Z$. Moreover, as the eigenspaces of $B_\lambda$ span $\C^N$,

\begin{equation}\label{eq:Fjsum}
\bigoplus_{j\in\Z}F_j(B)=A\times\C^N.
\end{equation}
For a complex vector bundle $F$ let $r[F]\in\KO(A)$ be the class of the underlying real bundle.

\begin{theorem}\label{thm:floor}
If $B_\lambda$ commutes with $J_0$ for all $\lambda\in X$ and has no integers as eigenvalues for $\lambda\in A$, then $L_B$ is invertible on $A$ and

\[
\sfl(L_B;X,A)=-\delta\Bigl(\sum_{j\in\Z}j\cdot r[F_j(B)]\Bigr)\in\KO^1(X,A).
\]
\end{theorem}

\begin{proof}
\emph{Step 1: Reduction to matrices.} By \eqref{eq:fourier}, the space $H^{1/2}(S^1,\R^{2N})$ is the orthogonal sum of the spaces $V_m=\{e^{mJ_0t}w:w\in\R^{2N}\}$, $m\in\Z$, and there are constants $c_m>0$ such that $\|e^{mJ_0t}w\|^2_{H^{1/2}}=c_m|w|^2$. Let $z=e^{mJ_0t}w$ and $z'=e^{m'J_0t}w'$. As $B_\lambda$ commutes with $J_0$ and thus with $e^{mJ_0t}$, we obtain from \eqref{eq:fourier}

\[
\int_0^{2\pi}\scal{J_0\dot z}{z'}\,dt+\int_0^{2\pi}\scal{B_\lambda z}{z'}\,dt=\int_0^{2\pi}\scal{e^{(m-m')J_0t}(B_\lambda-m)w}{w'}\,dt,
\]
which vanishes for $m\neq m'$ and is $2\pi\scal{(B_\lambda-m)w}{w'}$ for $m=m'$. Hence the spaces $V_m$ reduce $L_B$, and under the identification $V_m\cong\R^{2N}$, $e^{mJ_0t}w\mapsto w$, we have

\begin{equation}\label{eq:LBblock}
L_{B,\lambda}|_{V_m}=\tfrac{2\pi}{c_m}(B_\lambda-m),\qquad m\in\Z.
\end{equation}
In particular, the kernel of $L_{B,\lambda}$ is trivial if no eigenvalue of $B_\lambda$ is an integer. As $L_{B,\lambda}$ is a selfadjoint Fredholm operator, it is then invertible, and so $L_B$ is invertible on $A$.\\
\emph{Step 2: Reduction to finitely many $m$.} As $X$ is compact, there is $m_0\in\N$ such that $m_0>\|B_\lambda\|$ for all $\lambda\in X$. Then $B_\lambda-m$ is invertible for all $\lambda\in X$ if $|m|\geq m_0$. Let $V$ be the direct sum of the spaces $V_m$ for $|m|<m_0$, which is of finite dimension and reduces $L_B$. By \eqref{eq:LBblock}, the kernel of the restriction of $L_{B,\lambda}$ to $V^\perp$ is trivial, and so this restriction is invertible for all $\lambda\in X$ as in Step 1. Hence Corollary \ref{cor:reduce} and \eqref{eq:LBblock} yield

\begin{equation}\label{eq:LBsum}
\sfl(L_B;X,A)=\delta\bigl([E^-(L_B|_V)|_A]\bigr)=\sum_{|m|<m_0}\delta\bigl([E^-(B|_A-m)]\bigr).
\end{equation}

\emph{Step 3: Counting integers.} The eigenvalues of $B_\lambda$ are in $(-m_0,m_0)$, and so $F_j(B)=0$ unless $-m_0\leq j\leq m_0-1$. Let $|m|<m_0$ and $\lambda\in A$. The space $E^-(B_\lambda-m)$ is the sum of the eigenspaces of $B_\lambda$ for the eigenvalues smaller than $m$. As $m$ is an integer and there are no integers among the eigenvalues, an eigenvalue in $(j,j+1)$ is smaller than $m$ if and only if $j<m$. Hence

\[
[E^-(B|_A-m)]=\sum_{j<m}r[F_j(B)]\in\KO(A).
\]
For fixed $j$ with $-m_0\leq j\leq m_0-1$, the class $r[F_j(B)]$ appears in \eqref{eq:LBsum} for $m=j+1,\dots,m_0-1$, i.e.\ exactly $m_0-1-j$ times. Therefore

\[
\sfl(L_B;X,A)=\delta\Bigl(\sum_{j\in\Z}(m_0-1-j)\,r[F_j(B)]\Bigr)=(m_0-1)\,\delta\Bigl(\sum_{j\in\Z}r[F_j(B)]\Bigr)-\delta\Bigl(\sum_{j\in\Z}j\cdot r[F_j(B)]\Bigr).
\]
By \eqref{eq:Fjsum}, $\sum_jr[F_j(B)]$ is the class of a product bundle. Hence it is in the kernel of $\delta$, and the assertion follows.
\end{proof}

The rank of $\sum_jj\cdot r[F_j(B)]$ at $\lambda\in A$ is $2\sum_{l=1}^N\lfloor\mu_l(B_\lambda)\rfloor$. Hence, by Lemma \ref{lem:base}, the spectral flow is represented with respect to the base point $\lambda_0$ by

\[
2\sum_{l=1}^N\lfloor\mu_l(B_{\lambda_0})\rfloor-\sum_{j\in\Z}j\cdot r[F_j(B)]\in\rKO(A).
\]
For $X=[a,b]$, $A=\{a,b\}$ and $\lambda_0=b$ this is the integer $2\sum_{l=1}^N(\lfloor\mu_l(B_b)\rfloor-\lfloor\mu_l(B_a)\rfloor)$. If $B_a\leq B_b$, it is the number of integers between the eigenvalues of $B_a$ and $B_b$ that appears in \cite[Theorem 2.2]{CyJaWa}. The comparison principle now yields bifurcation for systems with non-autonomous linearisation. Let $k_n$ be the numbers in \eqref{eq:kn}.

\begin{theorem}\label{thm:nonaut}
Let $(X,A)=(D^n,S^{n-1})$, $n\geq2$, and let $S_\lambda(t)=D^2_z\mathcal H_\lambda(t,0)$. Let $B_\lambda$, $C_\lambda$, $\lambda\in X$, be continuous families of symmetric matrices that commute with $J_0$, do not have integers as eigenvalues for $\lambda\in A$, and satisfy

\[
B_\lambda\leq S_\lambda(t)\leq C_\lambda,\qquad\lambda\in A,\ t\in S^1.
\]
Let $k$ be twice the number of integers in the intervals $(\mu_l(B_\lambda),\mu_l(C_\lambda))$, $l=1,\dots,N$, counted with multiplicity, which does not depend on $\lambda\in A$. If $k=0$, or if $k<k_n$ and $\dot z=J_0S_\lambda(t)z$ has no $2\pi$-periodic solution $z\neq0$ for $\lambda\in A$, then

\[
\sfl(L_S;X,A)=-\delta\Bigl(\sum_{j\in\Z}j\cdot r[F_j(B)]\Bigr)=-\delta\Bigl(\sum_{j\in\Z}j\cdot r[F_j(C)]\Bigr)\in\KO^1(X,A).
\]
If the image of this class under $J$ is non-trivial, then there is a bifurcation point for \eqref{eq:ham} in $X\setminus A$.
\end{theorem}
\begin{proof}
The differences of $L_S$, $L_B$ and $L_C$ are compact since the embedding of $H^{1/2}(S^1,\R^{2N})$ into $L^2(S^1,\R^{2N})$ is compact, and $L_B\leq L_S\leq L_C$ on $A$.\\
The spaces $V_m$ reduce $L_B$ and $L_C$, which are positive multiples of $B_\lambda-m$ and $C_\lambda-m$ on $V_m$ by \eqref{eq:LBblock}. As $B_\lambda-m\leq C_\lambda-m$, the spaces $E^-(C_\lambda-m)$ and $E^+(B_\lambda-m)$ have trivial intersection, and $E^-(B_\lambda-m)\cap E^+(C_\lambda-m)$ is the orthogonal complement of their sum. Hence its dimension is the difference of the Morse indices of $B_\lambda-m$ and $C_\lambda-m$, which is twice the number of all $l$ such that $\mu_l(B_\lambda)<m<\mu_l(C_\lambda)$, where we use that $\mu_l(B_\lambda)\leq\mu_l(C_\lambda)$. Consequently, the rank of $E^-(L_B)\cap E^+(L_C)$ is $k$. It does not depend on $\lambda\in A$, as the eigenvalues are continuous and not integers on the connected space $A=S^{n-1}$.\\
If $k\neq0$, then $L_S$ is invertible on $A$ by assumption, as the kernel of $L_{S,\lambda}$ consists of the $2\pi$-periodic solutions of $\dot z=J_0S_\lambda(t)z$. Now the claim follows from Corollary \ref{cor:sandwich}, Theorem \ref{thm:floor} and Theorem \ref{thm:bif}.
\end{proof}

The following corollary gives a criterion that can be checked by counting integers. It only requires that the linearisation is close to a model system on the boundary of the parameter ball, whereas there is no assumption on the linearisation in the interior. As the eigenvalues of the model do not depend on $\lambda\in A$, the spectral flow vanishes along every path in $X$ with endpoints in $A$, and so the bifurcation cannot be found by the spectral flow of paths. The result also shows how different integers interact. For paths their contributions have the same sign if $B_a\leq B_b$. Here they cancel in pairs for $n=3$, but they add up for $n=5$.

\begin{corollary}\label{cor:clifford}
Let $\gamma_1,\dots,\gamma_n$ be the Pauli matrices if $n=3$, $N=2$, or generators of an irreducible representation of the complex Clifford algebra by Hermitian matrices if $n=5$, $N=4$, acting on $\C^N=(\R^{2N},J_0)$, so that $(\lambda\cdot\gamma)^2=|\lambda|^2I$ for $\lambda\cdot\gamma=\sum_j\lambda_j\gamma_j$. Let $X\subset\R^n$ be the closed ball of radius $R>0$ about $0$, and let $\kappa\in\R$ and $\rho\geq0$ be such that

\[
\|D^2_z\mathcal H_\lambda(t,0)-(\kappa I+\lambda\cdot\gamma)\|\leq\rho,\qquad|\lambda|=R,\ t\in S^1,
\]
and such that there are no integers in $[\kappa-R-\rho,\kappa-R+\rho]$ and $[\kappa+R-\rho,\kappa+R+\rho]$. Let $\nu$ be the number of integers in $(\kappa-R,\kappa+R)$. Then there is a bifurcation point for \eqref{eq:ham} in the interior of $X$ if
\begin{enumerate}[label=(\roman*)]
\item $n=3$ and $\nu$ is odd, or
\item $n=5$ and $\nu$ is not divisible by $24$.
\end{enumerate}
\end{corollary}

\begin{proof}
We apply Theorem \ref{thm:nonaut} to $B_\lambda=(\kappa-\rho)I+\lambda\cdot\gamma$ and $C_\lambda=(\kappa+\rho)I+\lambda\cdot\gamma$. For $|\lambda|=R$ their eigenvalues are $\kappa\pm R-\rho$ and $\kappa\pm R+\rho$, respectively, and so $k=0$ by assumption. The eigenspaces of $\lambda\cdot\gamma$ for the eigenvalues $\pm R$ are complex bundles $F^\pm$ over $S^{n-1}$ such that $F^+\oplus F^-$ is a product bundle. Hence

\[
\sfl(L_S;X,A)=-\delta\bigl(\lfloor\kappa+R\rfloor\,r[F^+]+\lfloor\kappa-R\rfloor\,r[F^-]\bigr)=-\nu\cdot\delta(r[F^+])\in\KO^1(X,A)\cong\rKO(S^{n-1}).
\]
We claim that $r[F^+]$ represents a generator of $\rKO(S^2)\cong\Z_2$ for $n=3$, and of $\rKO(S^4)\cong\Z$ for $n=5$. Let $\mathbb F=\C$ if $n=3$ and let $\mathbb F$ be the quaternions $\mathbb H$ if $n=5$. We write $\lambda=(x,t)\in\mathbb F\times\R$. Up to a unitary transformation of $\C^N=\mathbb F^2$ and the sign of $\lambda\cdot\gamma$, which only exchanges $F^+$ and $F^-$ and thus changes the sign of the class, we have

\[
\lambda\cdot\gamma=\begin{pmatrix}t&\bar x\\x&-t\end{pmatrix},
\]
where the matrix acts by multiplication from the left, and $\C\subset\mathbb F$ acts by multiplication from the right. Hence the fibre of $F^+$ over $\lambda=(x,t)$, $|\lambda|=R$, consists of all $(R+t,x)h$, $h\in\mathbb F$, if $t\neq-R$, and of all $(0,h)$ if $t=-R$. The map that assigns to $\lambda$ this line in $\mathbb F^2$ is a homeomorphism from $S^{n-1}$ onto the projective line $\mathbb F\mathrm P^1$. Therefore $F^+$ is the Hopf line bundle over $\mathbb F$, and the claim follows from Appendix \ref{app:rel}. Now the assertion is a consequence of Corollary \ref{cor:sphere}.
\end{proof}

For example, let $n=3$, $\kappa=1$ and $R=\frac12$, so that $\nu=1$ and the model is the linearisation in Theorem \ref{thm:osc}. The assumptions of Corollary \ref{cor:clifford} are satisfied if

\[
\|D^2_z\mathcal H_\lambda(t,0)-(I+\lambda\cdot\sigma)\|<\tfrac12,\qquad|\lambda|=\tfrac12,\ t\in S^1,
\]
and then there is a bifurcation point $\lambda^*$ with $|\lambda^*|<\frac12$. Hence the resonance in Theorem \ref{thm:osc} may be moved by a periodic forcing of the linear part, but it cannot be removed, and we have an explicit bound for the size of the forcing.\\
In Corollary \ref{cor:clifford} we have $k=0$, so that $B_\lambda\leq S_\lambda(t)\leq C_\lambda$ already implies that there are no non-trivial periodic solutions of the linearisation for $\lambda\in A$. For $n=5$ we have $k_5=3$, and so $k=2$ is allowed in Theorem \ref{thm:nonaut}. Then there can be systems between $B_\lambda$ and $C_\lambda$ that have non-trivial periodic solutions, and we have to assume that this is not the case for $S_\lambda(t)$ if $\lambda\in A$. The spectral flow is nevertheless determined by $B$ and $C$.


\appendix

\section{Topological K-theory}\label{app:K}

We collect the facts about real K-theory that are used in this paper. Proofs can be found in \cite{AtiyahK,Karoubi,LawsonMichelsohn,Husemoller}. All vector bundles are real unless otherwise stated, and all base spaces are compact Hausdorff spaces.

\subsection{Vector bundles and the group \texorpdfstring{$\KO(Y)$}{KO(Y)}}
The isomorphism classes of vector bundles over $Y$ are a commutative monoid under the direct sum. The abelian group $\KO(Y)$ consists of the formal differences $[E]-[F]$ of such classes, where $[E]-[F]=[E']-[F']$ if and only if there is a bundle $G$ such that

\[
E\oplus F'\oplus G\cong E'\oplus F\oplus G.
\]
The rank of a bundle may vary between different components of $Y$. The tensor product makes $\KO(Y)$ a commutative ring, and a continuous map $g:Y'\to Y$ induces a ring homomorphism $g^*:\KO(Y)\to\KO(Y')$ by the pullback of bundles. If $g_0,g_1$ are homotopic, then $g_0^*E\cong g_1^*E$ for every bundle $E$ and so $g_0^*=g_1^*$. In particular, if $E$ is a bundle over $Y\times[0,1]$, then the restrictions of $E$ to $Y\times\{0\}$ and $Y\times\{1\}$ are isomorphic. This is the reason why bundles of negative eigenspaces are invariant under homotopies of invertible operators.\\
We denote by $\Theta^m=Y\times\R^m$ the product bundle. The homomorphism $\Z\to\KO(Y)$, $m\mapsto[\Theta^m]$, is injective if $Y\neq\emptyset$, and it is an isomorphism if $Y$ is a point. As $\KO$ is invariant under homotopies, $\KO(X)=\Z$ for every contractible space $X$. If $y_0\in Y$ is a base point, then

\[
\rKO(Y)=\ker\bigl(\KO(Y)\to\KO(\{y_0\})\bigr),\qquad\KO(Y)=\rKO(Y)\oplus\Z .
\]
Hence $\KO(Y)/\Z\cong\rKO(Y)$, which is used in Section \ref{sec:def} to represent the spectral flow after the choice of a base point.\\
For every bundle $E$ over $Y$ there is a bundle $E^\perp$ such that $E\oplus E^\perp$ is a product bundle. Consequently, every element of $\KO(Y)$ is of the form $[E]-[\Theta^m]$, and $[E]=[F]$ if and only if $E\oplus\Theta^m\cong F\oplus\Theta^m$ for some $m$. If $Y$ is connected, then $[E]\in\Z$ if and only if $E$ is \emph{stably trivial}, i.e.\ $E\oplus\Theta^m$ is a product bundle for some $m$.\\
The following elementary fact was used in the proof of Theorem \ref{thm:class}.

\begin{lemma}\label{lem:subbundle}
Let $E,F\subset\Theta^m$ be isomorphic subbundles. Then $E\oplus0$ and $F\oplus0$ are homotopic as subbundles of $\Theta^m\oplus\Theta^m$.
\end{lemma}

\begin{proof}
Let $\varphi:E\to F$ be an isomorphism. The spaces $\{(\cos(t)u,\sin(t)\varphi(u)):u\in E_y\}$, $t\in[0,\frac\pi2]$, are a homotopy from $E\oplus0$ to $0\oplus F$. By using $F$ and the identity instead of $E$ and $\varphi$, we see that also $F\oplus0$ and $0\oplus F$ are homotopic.
\end{proof}


\subsection{Relative groups, periodicity and exact sequences}\label{app:rel}
Let $A\subset X$ be closed. If $A\neq\emptyset$, we set $\KO^0(X,A)=\rKO(X/A)$, where the base point of $X/A$ is the class of $A$, and $\KO^0(X,\emptyset)=\KO(X)$. For $m\in\N$ we define

\[
\KO^{-m}(X,A)=\KO^0(X\times D^m,X\times S^{m-1}\cup A\times D^m),\qquad\KO^{-m}(X)=\KO^{-m}(X,\emptyset).
\]
The Bott periodicity theorem yields natural isomorphisms $\KO^{-m-8}(X,A)\cong\KO^{-m}(X,A)$, by which the groups $\KO^m(X,A)$ are defined for all $m\in\Z$. In particular, $\KO^1(X,A)=\KO^{-7}(X,A)$. The groups of a point are

\begin{equation}\label{eq:KOpt}
\begin{array}{c|cccccccc}
m\text{ mod }8&0&1&2&3&4&5&6&7\\\hline
\KO^{-m}(\mathrm{pt})=\rKO(S^m)&\Z&\Z_2&\Z_2&0&\Z&0&0&0
\end{array}
\end{equation}
For $m\geq1$ the generators of the non-trivial groups $\rKO(S^m)$ can be described as follows for $m\leq8$. They are the classes $[E]-[\Theta^{\operatorname{rk}E}]$, where $E$ is the M\"obius bundle for $m=1$, the complex Hopf line bundle for $m=2$, the quaternionic Hopf line bundle for $m=4$ and the octonionic Hopf line bundle for $m=8$, each one considered as a real bundle.\\
The groups $\KO^m$ are a cohomology theory for compact pairs. This means that they are homotopy invariant, that $\KO^m(X,A)$ only depends on $X/A$ if $A\neq\emptyset$ (excision), and that there is a natural long exact sequence

\begin{equation}\label{eq:les}
\cdots\to\KO^{m}(X,A)\to\KO^{m}(X)\xrightarrow{\;i^*\;}\KO^{m}(A)\xrightarrow{\;\delta\;}\KO^{m+1}(X,A)\to\KO^{m+1}(X)\to\cdots
\end{equation}
Let $X$ be contractible and $A\neq\emptyset$. Then $\KO^m(X)=\KO^m(\mathrm{pt})$, and $i^*$ is injective as the inclusion of a point of $A$ into $X$ is a homotopy equivalence. Hence \eqref{eq:les} decomposes into the short exact sequences

\begin{equation}\label{eq:ses}
0\to\KO^m(\mathrm{pt})\xrightarrow{\;i^*\;}\KO^m(A)\xrightarrow{\;\delta\;}\KO^{m+1}(X,A)\to0.
\end{equation}
For $m=0$ this is \eqref{eq:delta}, and for $m=-1$ it is \eqref{eq:delta2}. For $(X,A)=(D^n,S^{n-1})$ we obtain

\[
\KO^1(D^n,S^{n-1})\cong\KO^{1-n}(\mathrm{pt}),\qquad\KO^0(D^n,S^{n-1})\cong\KO^{-n}(\mathrm{pt}),
\]
so that \eqref{eq:KOpt} gives the groups in Table \ref{tab}. The excision property was used in Proposition \ref{prop:add} in the form $\KO^1(D^n,W)\cong\rKO^1(\bigvee_jB_j/\partial B_j)\cong\bigoplus_j\KO^1(B_j,\partial B_j)$.


\subsection{Clutching and the group \texorpdfstring{$\KO^{-1}(Y)$}{KO-1(Y)}}\label{app:clutch}
Let $\alpha:Y\to\GL(k,\R)$ be continuous. If we identify $(y,0,v)$ and $(y,1,\alpha_y v)$ in $Y\times[0,1]\times\R^k$, then we obtain a vector bundle $E_\alpha$ over $Y\times S^1$, whose restriction to $Y\times\{1\}$ is a product bundle. The class $[\alpha]:=[E_\alpha]-[\Theta^k]$ belongs to

\[
\KO^{-1}(Y)=\KO^0(Y\times D^1,Y\times S^0)\cong\ker\bigl(\KO(Y\times S^1)\to\KO(Y\times\{1\})\bigr),
\]
and it only depends on the homotopy class of $\alpha$. Moreover, $[\alpha\oplus \beta]=[\alpha]+[\beta]=[\alpha\beta]$ if $\alpha$ and $\beta$ have the same size. In this way $\KO^{-1}(Y)$ is identified with the set $[Y,\GL(\infty,\R)]$. Here $\GL(\infty,\R)=\bigcup_k\GL(k,\R)$, where $B\in\GL(k,\R)$ is identified with $B\oplus1\in\GL(k+1,\R)$, has the direct limit topology, i.e.\ a subset is closed if and only if its intersection with $\GL(k,\R)$ is closed for all $k$. Every compact subset of $\GL(\infty,\R)$ is contained in some $\GL(k,\R)$, and so every continuous map $Y\to\GL(\infty,\R)$ is given by a map $Y\to\GL(k,\R)$ for some $k$. We can replace $\GL(\infty,\R)$ by the orthogonal group $\Or=\bigcup_k\Or(k)$ with the direct limit topology, since the inclusion $\Or\subset\GL(\infty,\R)$ is a homotopy equivalence by the polar decomposition.\\
In the same way, maps $\alpha:S^{m-1}\to\Or(k)$ define bundles over $S^m=D^m\cup D^m$, and this yields the isomorphisms

\[
\rKO(S^m)\cong\pi_{m-1}(\Or)\cong\pi_m(B\Or),\qquad m\geq1,
\]
where $\pi_0(\Or)=\Z_2$ and $B\Or$ is the classifying space of $\Or$.\\
There are products $\KO^{-l}(\mathrm{pt})\times\KO^{-m}(X,A)\to\KO^{-l-m}(X,A)$ which are defined by the exterior tensor product of bundles. They are natural, and they commute with $\delta$ up to sign. Let $\mathcal M$ be the M\"obius bundle over $S^1$ and

\[
\eta=[\mathcal M]-1\in\KO^{-1}(\mathrm{pt})=\rKO(S^1)\cong\Z_2 .
\]
Then $2\eta=0$, $\eta^2$ is the generator of $\KO^{-2}(\mathrm{pt})$ and $\eta^3=0$. Hence the multiplication

\[
\eta:\KO^{1-n}(\mathrm{pt})\to\KO^{-n}(\mathrm{pt})
\]
is surjective for $n\equiv1$, an isomorphism for $n\equiv2$ and trivial in all other cases mod $8$. This gives the values of $\ind(L)$ in Table \ref{tab}. As $\mathcal M$ is obtained from the clutching function $-1\in\GL(1,\R)$, the clutching function that is $-1$ on a subbundle $E\subset\Theta^k$ and $1$ on $E^\perp$ represents $\eta\cdot[E]$. This was the main step in the proof of Theorem \ref{thm:ind}.


\subsection{Complex K-theory}
The groups $\K^m(X,A)$ are defined in the same way by complex vector bundles. Here the periodicity is $\K^{-m-2}(X,A)\cong\K^{-m}(X,A)$, and $\widetilde{\K}(S^m)$ is $\Z$ for even $m$ and $0$ for odd $m$. The complexification of real bundles and the underlying real bundles of complex bundles define natural homomorphisms

\[
c:\KO(Y)\to\K(Y),\qquad r:\K(Y)\to\KO(Y).
\]
If $E$ is a real bundle, then the real bundle underlying $E\otimes\C$ is $E\oplus E$. If $F$ is a complex bundle, then the complexification of its underlying real bundle is $F\oplus\overline F$, where $\overline F$ denotes the conjugate bundle. Hence

\[
r(c([E]))=2[E],\qquad c(r([F]))=[F]+[\overline F].
\]
The homomorphism $c:\rKO(S^m)\to\widetilde{\K}(S^m)$ is trivial for $m\equiv1,2$ mod $8$ and injective for $m\equiv0,4$ mod $8$. Hence the elements of order $2$, for which $J$ is injective by \eqref{eq:JOS} below, are not visible in complex K-theory. The homomorphism $r:\widetilde{\K}(S^2)\cong\Z\to\rKO(S^2)\cong\Z_2$ is surjective. If $E$ is a complex line bundle over $S^2$ with first Chern number $j$, then the second Stiefel--Whitney class of $r(E)$ is the reduction of $j$ modulo $2$, and so $r([E]-1)\neq0$ if and only if $j$ is odd. We used this in Section \ref{sec:ham}.


\subsection{Sphere bundles and the \texorpdfstring{$J$}{J}-homomorphism}\label{app:J}
Let $E$ be a vector bundle over $Y$ with a Euclidean metric, and let $S(E)$ be its bundle of unit spheres. The bundles $S(E)$ and $S(F)$ are \emph{fibre homotopy equivalent} if there are maps $S(E)\to S(F)$ and $S(F)\to S(E)$ over $Y$ whose compositions are homotopic to the identities through maps over $Y$. This is weaker than the existence of an isomorphism $E\cong F$. The quotient

\[
J:\KO(Y)\to\JO(Y)=\KO(Y)/T(Y)
\]
was defined in Section \ref{sec:bif}, where $T(Y)$ is the subgroup generated by all $[E]-[F]$ such that $S(E\oplus\Theta^m)$ and $S(F\oplus\Theta^m)$ are fibre homotopy equivalent for some $m$. This group is natural in $Y$, and $\JO(X)=\Z$ if $X$ is contractible. In particular,

\begin{equation}\label{eq:Jtriv}
S(E\oplus\Theta^m)\text{ fibre homotopy trivial for some }m\quad\Longrightarrow\quad J([E])=J([\Theta^{\operatorname{rk}E}])\in\Z\subset\JO(Y).
\end{equation}
For spheres, the groups have been computed by Adams \cite{Adams}, where the final step for $m\equiv0$ mod $4$ uses the Adams conjecture, which was proved by Quillen and Sullivan, see \cite{Husemoller}. The result is

\begin{equation}\label{eq:JOS}
\widetilde{\JO}(S^m)\cong\begin{cases}\Z_2,&m\equiv1,2\text{ mod }8,\\\Z/b_l,&m=4l,\\0,&\text{otherwise},\end{cases}
\end{equation}
where $b_l$ is the denominator of $B_{2l}/4l$ in lowest terms. The first values are $b_1=24$, $b_2=240$, $b_3=504$. Under the isomorphism $\rKO(S^m)\cong\pi_{m-1}(\Or)$, this is the image of the classical stable $J$-homomorphism $\pi_{m-1}(\Or)\to\pi_{m-1}^s$ into the stable homotopy groups of spheres. In particular, $J:\rKO(S^m)\to\widetilde{\JO}(S^m)$ is injective if and only if $m$ is not divisible by $4$.


\subsection{Stiefel--Whitney classes}\label{app:SW}
We recall some facts about Stiefel--Whitney classes from \cite{MilnorStasheff}, where all proofs can be found. In this section all cohomology groups have coefficients in $\Z_2$. To every vector bundle $E$ over $Y$ there are associated classes $w_j(E)\in H^j(Y)$, $j\geq0$, which are uniquely determined by the following properties.

\begin{enumerate}[label=(\roman*)]
\item $w_0(E)=1$ and $w_j(E)=0$ if $j>\operatorname{rk}E$.
\item $w_j(g^*E)=g^*w_j(E)$ for every continuous map $g:Y'\to Y$.
\item $w_j(E\oplus F)=\sum_{i=0}^jw_i(E)w_{j-i}(F)$.
\item $w_1(\mathcal M)\neq0\in H^1(S^1)\cong\Z_2$ for the M\"obius bundle $\mathcal M$ over $S^1$.
\end{enumerate}
The total class $w(E)=1+w_1(E)+w_2(E)+\cdots$ satisfies $w(E\oplus F)=w(E)w(F)$ by (iii). As a product bundle is a pullback of a bundle over a point, (ii) implies that $w(\Theta^m)=1$. Hence $w(E\oplus\Theta^m)=w(E)$, i.e.\ the Stiefel--Whitney classes are invariants of the stable isomorphism class. By setting $w([E]-[F])=w(E)w(F)^{-1}$, they are defined on $\KO(Y)$, and as they are trivial on product bundles, also on the quotient $\KO(Y)/\Z$. Note that $w_1$ is a homomorphism, whereas $w_2(E\oplus F)=w_2(E)+w_1(E)w_1(F)+w_2(F)$.\\
The class $w_1(E)$ vanishes if and only if $E$ is orientable. More precisely, for a loop $\gamma:S^1\to Y$ we have $\gamma^*w_1(E)\neq0$ if and only if the orientation of the fibres changes along $\gamma$. If $E$ is the real bundle underlying a complex vector bundle, then $w_{2j}(E)$ is the reduction of the Chern class $c_j(E)$ modulo $2$, and the classes $w_j(E)$ vanish for odd $j$. For spheres, the only class that can be non-trivial is $w_m:\rKO(S^m)\to H^m(S^m)\cong\Z_2$, which is a homomorphism, and

\begin{equation}\label{eq:SWspheres}
w_m\neq0\text{ on }\rKO(S^m)\quad\Longleftrightarrow\quad m\in\{1,2,4,8\}.
\end{equation}
For these $m$ the class $w_m$ is non-trivial for the generators in the previous sections that are given by the Hopf bundles. That it vanishes for all other $m$ is a consequence of Bott periodicity, see \cite{AtHi}.

\begin{proposition}[{\cite[Th\'eor\`eme IV.4]{Thom}}]\label{prop:SWJ}
If $S(E\oplus\Theta^l)$ and $S(F\oplus\Theta^m)$ are fibre homotopy equivalent for some $l,m\geq0$, then $w(E)=w(F)$. Hence the Stiefel--Whitney classes are defined on $\JO(Y)$, and they vanish for $j\geq1$ on classes in $\Z\subset\JO(Y)$.
\end{proposition}
\begin{proof}
As the classes $w_j$ do not change if a product bundle is added, we can assume that $l=m=0$, and then this is \cite[Th\'eor\`eme IV.4]{Thom}. It follows from Thom's formula $w_j(E)=\varphi_E^{-1}(\mathrm{Sq}^j\tau_E)$, where $\tau_E$ is the Thom class, $\varphi_E$ the Thom isomorphism and $\mathrm{Sq}^j$ the $j$-th Steenrod square, as these are compatible with fibre homotopy equivalences. Thus $w$ is trivial on the subgroup $T(Y)$ of $\KO(Y)$, and the remaining assertions follow.
\end{proof}

The Pontryagin classes are not invariants of the fibre homotopy type of $S(E)$, but they are invariants of $\KO(Y)$ up to torsion. For $Y=S^{4l}$, the class $p_l$ yields an injective homomorphism $\rKO(S^{4l})\to H^{4l}(S^{4l};\Z)\cong\Z$, which was used in \eqref{eq:kn}.


\section{Bartsch's Conley index over a space}\label{app:Conley}

In this section we recall Bartsch's Conley index over a space from \cite{Bartsch92}, as it is used in the proof of Theorem \ref{thm:bif}. The results of this section are essentially due to Bartsch. We include some proofs, as we need them for pairs $(X,A)$ where $A$ is not necessarily connected. For the ordinary Conley index we refer to \cite{Conley,Salamon}.

\subsection{Definition}
Let $\Lambda$ be a compact metrisable space, let $p:Z\to\Lambda$ be a locally trivial bundle with non-compact fibres, where $Z$ is a locally compact metric space, and let $\varphi$ be a local flow on $Z$ that leaves the fibres $Z_\lambda=p^{-1}(\lambda)$ invariant. In our application, $Z=\Lambda\times\R^q$ and $\varphi$ is given by a family of ordinary differential equations on $\R^q$ with parameter $\lambda\in\Lambda$. For $N\subset Z$ we set $N_\lambda=N\cap Z_\lambda$.\\
A compact set $N\subset Z$ is an \emph{isolating neighbourhood} if the maximal invariant subset

\[
\inv(N)=\{z\in N:\varphi(z,\R)\subset N\}
\]
is contained in the interior of $N$. A set $S\subset Z$ is an \emph{isolated invariant set} if $S=\inv(N)$ for an isolating neighbourhood $N$. An \emph{index pair} for $S$ over $\Lambda$ is a pair $(N,M)$ of compact sets $M\subset N\subset Z$ such that $M_\lambda\neq\emptyset$ for all $\lambda\in\Lambda$ and

\begin{enumerate}[label=(\roman*)]
\item $S$ is the maximal invariant subset of the closure of $N\setminus M$, and it is contained in the interior of $N\setminus M$,
\item $M$ is positively invariant relative to $N$, i.e.\ if $z\in M$ and $\varphi(z,[0,t])\subset N$, then $\varphi(z,[0,t])\subset M$,
\item $M$ is an exit set for $N$, i.e.\ if $z\in N$ and $\varphi(z,t)\notin N$ for some $t>0$, then there is $t'\in[0,t]$ such that $\varphi(z,[0,t'])\subset N$ and $\varphi(z,t')\in M$.
\end{enumerate}
Apart from the condition $M_\lambda\neq\emptyset$, this is the usual definition of an index pair for the flow on $Z$. The condition can always be achieved by adding to $N$ and $M$ a compact set which is disjoint from $N$ and meets every fibre. Such a set exists as $N$ is compact and the fibres are not.\\
A \emph{space over $\Lambda$} is a topological space $E$ with a continuous map $\pi:E\to\Lambda$, and the sets $\pi^{-1}(\lambda)$ are its fibres. Let $(N,M)$ be an index pair for $S$ over $\Lambda$. We collapse every set $M_\lambda$ to a point $\beta(\lambda)$ and denote the quotient of $N$ by $N/_{\!\Lambda}M$. By the map induced by $p$, this is a space over $\Lambda$ with fibres $N_\lambda/M_\lambda$ and a section $\beta$ of base points. A \emph{based fibre homotopy equivalence} between two spaces over $\Lambda$ with sections is a fibre homotopy equivalence such that all maps and homotopies preserve the sections.

\begin{theorem}[{\cite[Lemmas 2.2 and 2.3]{Bartsch92}}]
Every isolated invariant set $S$ has an index pair over $\Lambda$, and the based fibre homotopy type of $N/_{\!\Lambda}M$ does not depend on the choice of the index pair.
\end{theorem}

In \cite{Bartsch92} the base space is assumed to be connected, which we do not want to require as we apply the theorem to $\Lambda=A$. The existence of an index pair in the usual sense is shown in \cite{Conley} and \cite[Theorem 4.3]{Salamon}, and as explained above, it can be modified such that $M_\lambda\neq\emptyset$ for all $\lambda\in\Lambda$. For the convenience of the reader, we include a proof of the second assertion, which is based on the maps from \cite[Lemma 4.7]{Salamon} that are also used in \cite{Bartsch92}. It shows that the connectedness is not needed.

\begin{proof}[Proof of the independence of the index pair]
Let $(N,M)$ and $(N',M')$ be index pairs for $S$ over $\Lambda$. We first note that there is $T>0$ such that

\begin{equation}\label{eq:T}
\varphi(z,[-T,T])\subset N\setminus M\ \Longrightarrow\ z\in N'\setminus M',\qquad\varphi(z,[-T,T])\subset N'\setminus M'\ \Longrightarrow\ z\in N\setminus M.
\end{equation}
Indeed, if the first implication does not hold for any $T$, then there are $z_n\notin N'\setminus M'$ such that $\varphi(z_n,[-n,n])\subset N\setminus M$. As $N$ is compact, we can assume that $z_n$ converges to some $z$. Then $\varphi(z,\R)$ is contained in the closure of $N\setminus M$, and so $z\in S$ by (i). This is a contradiction, as $S$ is contained in the interior of $N'\setminus M'$. The second implication is shown in the same way.\\
Let $U$ be the set of all $z\in N$ such that

\[
\varphi(z,[0,2T])\subset N\setminus M\qquad\text{and}\qquad\varphi(z,[T,3T])\subset N'\setminus M',
\]
and define $f:N\to N'/_{\!\Lambda}M'$ by $f(z)=\varphi(z,3T)$ if $z\in U$ and $f(z)=\beta'(p(z))$ if $z\notin U$. We claim that $f$ is continuous. If $z\in U$ and $z'\in N$ is sufficiently close to $z$, then $\varphi(z',[0,2T])$ does not meet $M$, and so it is contained in $N\setminus M$ by (iii). Now $\varphi(z',T)\in N'\setminus M'$ by \eqref{eq:T}, and as $\varphi(z',[T,3T])$ does not meet $M'$ if $z'$ is close to $z$, it is contained in $N'\setminus M'$ by (iii). Hence $U$ is open in $N$ and $f$ is continuous on $U$. Let now $z\in N\setminus U$ be the limit of a sequence $z_n\in U$. Then $\varphi(z,[0,2T])\subset N$ and $\varphi(z,[T,3T])\subset N'$. If $\varphi(z,3T)\notin M'$, then $\varphi(z,[T,3T])\subset N'\setminus M'$ by (ii), and so $\varphi(z,2T)\in N\setminus M$ by \eqref{eq:T}. Hence $\varphi(z,[0,2T])\subset N\setminus M$ by (ii), which contradicts $z\notin U$. Consequently, $\varphi(z,3T)\in M'$ and $f(z_n)=\varphi(z_n,3T)$ converges to $\beta'(p(z))=f(z)$.\\
As $U\cap M=\emptyset$ and $\varphi$ leaves the fibres invariant, $f$ induces a map $N/_{\!\Lambda}M\to N'/_{\!\Lambda}M'$ over $\Lambda$ which preserves the sections. Let $f':N'/_{\!\Lambda}M'\to N/_{\!\Lambda}M$ be the map that is obtained by interchanging the index pairs. By \eqref{eq:T}, $(f'\circ f)(z)=\varphi(z,6T)$ if $\varphi(z,[0,6T])\subset N\setminus M$, and $(f'\circ f)(z)=\beta(p(z))$ otherwise. If we replace $6T$ in this formula by $s\in[0,6T]$, then we obtain a homotopy from the identity to $f'\circ f$ over $\Lambda$ which preserves the sections, where the continuity is shown as above. The same argument applies to $f\circ f'$.
\end{proof}

The based fibre homotopy type of $N/_{\!\Lambda}M$ is the \emph{Conley index of $S$ over $\Lambda$} and denoted by $\mathcal C(S,\Lambda)$. Its fibre over $\lambda$ is the ordinary Conley index of $S_\lambda$ for the flow on $Z_\lambda$. If $K\subset\Lambda$ is closed, then $(N\cap p^{-1}(K),M\cap p^{-1}(K))$ is an index pair for $S\cap p^{-1}(K)$ over $K$, as all conditions are inherited by the restriction to a union of fibres. Hence

\begin{equation}\label{eq:restr}
\mathcal C(S\cap p^{-1}(K),K)=\mathcal C(S,\Lambda)|_K.
\end{equation}

\subsection{Continuation}
The ordinary Conley index of $S_\lambda$ is invariant under continuation, i.e.\ it does not depend on $\lambda$ up to homotopy equivalence if $\Lambda$ is connected. The following theorem contains more information, as it is a statement about the whole family.

\begin{theorem}[{\cite[Theorems 3.1 and 3.3]{Bartsch92}}]\label{thm:contin}
Let $\Lambda$ be connected and locally contractible in the sense of Theorem \ref{thm:bif}.
\begin{enumerate}[label=(\roman*)]
\item The index $\mathcal C(S,\Lambda)$ is locally trivial up to based fibre homotopy equivalences.
\item If $\Lambda$ is contractible and $\lambda_0\in\Lambda$, then $\mathcal C(S,\Lambda)$ is based fibre homotopy equivalent to the product $\Lambda\times\mathcal C(S_{\lambda_0})$, where $\mathcal C(S_{\lambda_0})$ is the ordinary Conley index of $S_{\lambda_0}$.
\end{enumerate}
\end{theorem}

We indicate how (ii) follows from (i). By a theorem of Dold \cite{Dold}, a space over $\Lambda$ as in (i) has the weak covering homotopy property, and pullbacks of such spaces by homotopic maps are fibre homotopy equivalent. If $\Lambda$ is contractible, then the identity of $\Lambda$ is homotopic to the constant map $\lambda_0$. The pullbacks of $\mathcal C(S,\Lambda)$ by these maps are $\mathcal C(S,\Lambda)$ and $\Lambda\times\mathcal C(S_{\lambda_0})$, respectively.

\subsection{Families of non-degenerate critical points}
Let $K$ be a compact metrisable space, $B\subset\R^q$ an open ball about $0$, and let $g:K\times B\to\R$ be a continuous family of $C^2$-functions as in the introduction such that $\nabla g_\lambda(0)=0$ for all $\lambda\in K$. We assume that the Hessians $\ell_\lambda$ of $g_\lambda$ at $0$ are invertible for all $\lambda\in K$. Then the flow of $\dot y=-\nabla g_\lambda(y)$ has a hyperbolic rest point at $0$, and the tangent space of its unstable manifold is $V_\lambda=E^-(\ell_\lambda)$. The next proposition is \cite[Remark 2.5(b)]{Bartsch92} for gradient flows. As no proof is given there, we include one for the convenience of the reader. Note that $K=A$ is an arbitrary compact space in our application, and in particular it does not need to be connected. To obtain a flow on $K\times\R^q$, we multiply the vector field by a cut-off function that has compact support in $B$ and is $1$ in a neighbourhood of $0$.

\begin{proposition}[{\cite[Remark 2.5(b)]{Bartsch92}}]\label{prop:hyp}
The set $K\times\{0\}$ is an isolated invariant set, and its Conley index over $K$ is the sphere bundle $S(V\oplus\Theta^1)$ with a constant section of $S(\Theta^1)$ as base points.
\end{proposition}
\begin{proof}
Let $W_\lambda=V_\lambda^\perp=E^+(\ell_\lambda)$. As $K$ is compact, there is $c>0$ such that

\[
\scal{\ell_\lambda v}{v}\leq-2c|v|^2,\qquad\scal{\ell_\lambda w}{w}\geq2c|w|^2,\qquad v\in V_\lambda,\ w\in W_\lambda,\ \lambda\in K,
\]
and $\rho>0$ such that $|\nabla g_\lambda(y)-\ell_\lambda y|\leq c|y|$ if $|y|\leq2\rho$. We choose $\rho$ so small that the cut-off function is $1$ for $|y|\leq2\rho$. Let

\[
N=\{(\lambda,v+w):v\in V_\lambda,\ w\in W_\lambda,\ |v|\leq\rho,\ |w|\leq\rho\},\qquad M=\{(\lambda,v+w)\in N:|v|=\rho\}.
\]
Along an orbit $y=v+w$ in $N$ we have

\begin{align*}
\tfrac12\tfrac{d}{dt}|v|^2&=-\scal{\nabla g_\lambda(y)}{v}\geq2c|v|^2-c|y||v|,\\
\tfrac12\tfrac{d}{dt}|w|^2&=-\scal{\nabla g_\lambda(y)}{w}\leq-2c|w|^2+c|y||w|.
\end{align*}
As $|y|\leq\sqrt2\rho$, $|v|$ is strictly increasing if $|v|=\rho$, and $|w|$ is strictly decreasing if $|w|=\rho$. Hence orbits can only leave $N$ through $M$, and they leave $N$ immediately at points of $M$, which shows (ii) and (iii). Moreover, as $|v|+|w|\leq\sqrt2|y|$,

\[
\tfrac12\tfrac{d}{dt}\bigl(|v|^2-|w|^2\bigr)\geq2c|y|^2-c|y|(|v|+|w|)\geq(2-\sqrt2)c|y|^2 .
\]
If an orbit stays in $N$ for all times, then $|v|^2-|w|^2$ is bounded and non-decreasing along the orbit. The function is constant on its limit sets, which are invariant, and so they are $\{0\}$ by the previous estimate. Hence $|v|^2-|w|^2$ tends to $0$ for $t\to\pm\infty$, so that it is constant and $y=0$. This shows $\inv(N)=K\times\{0\}$. As this set is contained in the interior of $N\setminus M$, we also have (i), and so $(N,M)$ is an index pair if $V_\lambda\neq0$ for all $\lambda\in K$.\\
The fibres of $N/_{\!K}M$ are $(D(V_\lambda)\times D(W_\lambda))/(S(V_\lambda)\times D(W_\lambda))$, where $D$ and $S$ denote the discs and spheres of radius $\rho$. By contracting $D(W_\lambda)$ to $0$, $N/_{\!K}M$ is based fibre homotopy equivalent to the space over $K$ with the fibres $D(V_\lambda)/S(V_\lambda)$. This is the fibrewise one-point compactification of $V$, and by the stereographic projection it is homeomorphic to $S(V\oplus\Theta^1)$. The set of all $\lambda\in K$ such that $V_\lambda=0$ is open and closed. For these $\lambda$ we have $M_\lambda=\emptyset$, and we have to add a base point to $N_\lambda/M_\lambda\simeq\{0\}$. The result is $S^0=S(0\oplus\R)$ as claimed.
\end{proof}

In terms of Appendix \ref{app:J}, the passage from the bundle $V$, which can be called the Morse index of $K\times\{0\}$ over $K$, to its Conley index over $K$ is the $J$-homomorphism.

\begin{remark}
The families of non-degenerate critical points in Proposition \ref{prop:hyp} show why the index over a space is needed. If $K$ is connected, then the ordinary Conley indices of $0$ are spheres of the same dimension for all $\lambda\in K$, and they do not contain any information about $V$. The ordinary Conley index of $K\times\{0\}$ for the flow on $K\times\R^q$ is the Thom space of $V$. It depends on $V$, but the projection to $K$ is lost.
\end{remark}

\section*{Declaration of generative AI and AI-assisted technologies in the manuscript preparation process}
During the preparation of this work the author used Claude (Anthropic). The paper is based on an unfinished draft of the author from 2014, which introduces the Morse class for families of essentially positive operators and contains the bifurcation theorem for this case in terms of the $J$-homomorphism, with a proof by cogredient parametrices, finite-dimensional reductions and Bartsch's Conley index over a space. The draft also contains a worked-out example, families of Dirichlet problems for systems of ordinary differential equations, with a formula for their Morse class in terms of bundles of eigenspaces of the coefficient matrices and its proof. The idea of this example has been developed further for Hamiltonian systems in Theorem \ref{thm:floor}. Starting from this material, the author used Claude as a supporting tool for literature searches, the development and formulation of further definitions, statements and proofs extending beyond the original draft, numerical checks of examples, and assistance with writing the manuscript. After using this tool, the author checked all statements, proofs and references independently, edited the content as needed, and takes full responsibility for the content of the article.

\vspace*{1.5cm}

\begin{minipage}{0.6\textwidth}

Nils Waterstraat\\
Martin-Luther-Universit\"at Halle-Wittenberg\\
Naturwissenschaftliche Fakult\"at II\\
Institut f\"ur Mathematik\\
06099 Halle (Saale)\\
Germany\\
nils.waterstraat@mathematik.uni-halle.de
\end{minipage}

\end{document}